\documentclass[11pt]{article}
\usepackage[margin=1in]{geometry}
\usepackage[T1]{fontenc}
\usepackage{lmodern}
\usepackage{xcolor}
\usepackage{amsmath,amssymb,amsthm,mathtools,mathrsfs}
\usepackage{enumitem,microtype}
\usepackage{tikz}
\usepackage{float}
\usepackage[hidelinks]{hyperref}
\definecolor{trianglefill}{RGB}{210,224,236}
\definecolor{overlapfill}{RGB}{157,188,214}
\definecolor{outline}{RGB}{51,51,51}
\hypersetup{pdftitle={Simple weight modules of sl(3)},
 pdfsubject={Classification of simple weight modules},
 pdfauthor={Dimitar Grantcharov, Jonas T. Hartwig, and Khoa Nguyen}}
\setlist[enumerate]{label=\textup{(\roman*)},leftmargin=2em,itemsep=3pt}
\numberwithin{equation}{section}
\theoremstyle{plain}
\newtheorem{thm}{Theorem}[section]
\newtheorem{prop}[thm]{Proposition}
\newtheorem{lem}[thm]{Lemma}
\newtheorem{cor}[thm]{Corollary}
\theoremstyle{definition}
\newtheorem{defn}[thm]{Definition}
\newtheorem{rmk}[thm]{Remark}
\newtheorem{ex}[thm]{Example}
\newcommand{\C}{\mathbb C}
\newcommand{\Z}{\mathbb Z}
\newcommand{\g}{\mathfrak g}
\newcommand{\h}{\mathfrak h}
\newcommand{\s}{\mathfrak s}

\newcommand{\cG}{\mathcal G}
\newcommand{\cQ}{\mathcal Q}
\newcommand{\cX}{\mathcal X}
\newcommand{\Irr}{\operatorname{Irr}}
\newcommand{\soc}{\operatorname{soc}}
\newcommand{\Supp}{\operatorname{Supp}}
\newcommand{\Ann}{\operatorname{Ann}}

\newcommand{\gr}{\operatorname{gr}}
\newcommand{\GK}{\operatorname{GKdim}}
\newcommand{\GL}{\operatorname{GL}}

\newcommand{\Specm}{\operatorname{Specm}}

\newcommand{\slthree}{\mathfrak{sl}_3}

\title{Simple weight modules of $\mathfrak{sl}_3$}
\author{Dimitar Grantcharov \and Jonas T. Hartwig \and Khoa Nguyen }
\date{}

\begin{document}
\maketitle
\vspace{-1.7em}

\begin{abstract}
We classify simple weight $\mathfrak{sl}_3$-modules with arbitrary
weight multiplicities. Modules that are Gelfand--Tsetlin for one of
the three root $\mathfrak{sl}_2$-subalgebras are classified in
\cite{FGR}. Simple weight $\mathfrak{sl}_3$-modules with central
character $\chi$ and a weight $\lambda$ in their support correspond to simple modules over
a quotient of the centralizer
$U(\mathfrak{sl}_3)^\h$ of a Cartan subalgebra $\h$.
We show that this quotient is isomorphic to a
quantization $D(q)$ of the Kleinian
singularity of type $D_4$, where $q$
is an explicit monic quartic depending on $\lambda$ and $\chi$.
For fixed $\lambda$ and $\chi$, using localization, we parametrize
the simple weight modules that are not Gelfand--Tsetlin for any
of the three root subalgebras by $r\times r$ matrices $C(x)$
with rational function entries satisfying the identity
$C(x)C(1-x)=I_r$, an irreducibility condition, and two
explicit eigenvector conditions. The matrices are
considered up to the equivalence
$C(x)\sim G(x)^{-1}C(x)G(x-1)$ for
$G(x)\in\GL_r(\C(x^2))$.
Every such module has countably infinite weight multiplicities
and Gelfand--Kirillov dimension three.
\end{abstract}



\section*{Introduction}
The classification of simple weight modules with finite
weight multiplicities over finite-dimensional complex
simple Lie algebras was completed by Mathieu \cite{Mathieu},
building on earlier work of Benkart, Britten, Fernando,
Futorny, Joseph, Lemire, and others. The classification with unrestricted
weight multiplicities remains largely open.
For $\mathfrak{sl}_2$, the classification of all simple modules was
obtained by Block \cite{Block} using localization and differential
operators with rational function coefficients; see also
\cite[Chapter~6]{Mazorchuk}. Futorny, Ovsienko, and Saor\'in
studied Gelfand--Tsetlin categories in \cite{FOSGT} and developed
in \cite{FOSTorsion} a general approach to the stratification of
module categories by torsion theories associated with commutative
Harish--Chandra subalgebras.
For $\mathfrak{sl}_3$, the simple Gelfand--Tsetlin modules,
including those with infinite weight multiplicities,
are classified in \cite{FGR}.
Constructions of simple non-Gelfand--Tsetlin weight
modules with infinite-dimensional weight spaces appear
in \cite{FLLZ,GuoLiu}.

In this paper we classify all simple weight $\mathfrak{sl}_3$-modules
with arbitrary weight multiplicities. To formulate the
classification, we first introduce some notation. For $1\leq i<j\leq3$,
let $\Gamma_{ij}$ be the Gelfand--Tsetlin subalgebra associated with
the root $\mathfrak{sl}_2$-subalgebra indexed by $\{i,j\}$.
If at least one $\Gamma_{ij}$ acts locally finitely on a simple weight
module $M$, after a suitable Weyl-group twist, we can identify $M$
according to the classification in \cite{FGR}. We call a simple weight
module $M$ \emph{residual} if none of the three algebras $\Gamma_{ij}$
acts locally finitely on $M$. For a residual module $M$, every root
vector of $\mathfrak{sl}_3$ acts injectively and
$\Supp M=\lambda+Q$ for any $\lambda\in\Supp M$, where $Q$ is the
root lattice.

Let $U=U(\mathfrak{sl}_3)$, let $\h$ be the standard (diagonal) Cartan
subalgebra of $\mathfrak{sl}_3$, and let
$U_0=\{a\in U:[H,a]=0\text{ for all }H\in\h\}$.
For a weight $\lambda$ and a central character $\chi$, let
$R_{\lambda,\chi}$ be the algebra obtained from $U_0$ by specializing
the Cartan and central elements according to $\lambda$ and $\chi$,
respectively. We show that $R_{\lambda,\chi}$ is isomorphic to
$D(q_{\lambda,\chi})$, where $D(q)$ is Boddington's quantization of
the Kleinian singularity of type $D_4$ \cite{Boddington} and
$q_{\lambda,\chi}$ is an explicit monic quartic
(Proposition~\ref{prop-quartic}).
Proposition~\ref{prop-reconstruction} shows that the restriction
functor $M\mapsto M_\lambda$ induces a bijection between the
isomorphism classes of simple weight $U$-modules with central
character $\chi$ and nonzero $\lambda$-weight space, and the
isomorphism classes of simple $R_{\lambda,\chi}$-modules.

The realization in \cite[Theorem~1.1]{Hartwig}, based on
Boddington's embedding, identifies the localization
of $D(q)$ at $S=\C[u]\setminus\{0\}$ with
$$
 \cQ=(\C(x)[T,T^{-1};\sigma])^\sharp,
 \qquad \sigma(f(x))=f(x-1),\quad x^\sharp=-x,\quad
 T^\sharp=T^{-1}.
$$

Here $u$ is the generator of $D(q)$ whose image in
$\cQ$ is $x^2$. In particular, $\cQ$ is independent of $q$. We prove that every simple
$\cQ$-module has a unique simple $D(q)$-submodule, contained in every
nonzero $D(q)$-submodule. Conversely, every simple $D(q)$-module which
is torsion-free over $\C[u]$ is obtained in this way. The existence
of the simple submodule follows from a finite-length theorem for
finitely generated $D(q)$-modules of finite rank over
$\C[u]$, proved by passing to the Morita equivalent principal flag
order $F(q)$ of \cite{Hartwig} and using the theory of Galois orders
\cite{FO14,Webster}.

The simple $\cQ$-modules, in turn, correspond to finite-rank rational
difference systems with reflection, represented by matrices
$C(x)\in\GL_r(\C(x))$ satisfying $C(x)C(1-x)=I_r$,
subject to an irreducibility condition and modulo the  equivalence relation
$$
 C(x) \sim G(x)^{-1}C(x)G(x-1),
 \qquad G(x)\in\GL_r(\C(x^2)).
$$

For a fixed $(\lambda,\chi)$, such systems parametrize
the simple weight modules with central character $\chi$
and nonzero $\lambda$-weight space on which
$\Gamma_{12}$ does not act locally finitely. Two eigenvector conditions
determine when $\Gamma_{13}$ or $\Gamma_{23}$ acts locally finitely.
For the classification of residual modules, we fix a representative
$\lambda\in\bar\lambda$ for each coset $\bar\lambda\in\h^*/Q$.
The isomorphism classes of residual simple weight
$\mathfrak{sl}_3$-modules are parametrized by triples
$(\bar\lambda,\chi,[r,C])$ satisfying two explicit
conditions that exclude the remaining
Gelfand--Tsetlin cases.
Changing the representative $\lambda$ may change the matrix class
$[r,C]$, but not the isomorphism class of the corresponding module.
For a residual module $M$, we prove
$\dim_\C M_\mu=\aleph_0$ for all $\mu\in\Supp M$
and $\GK_U M=3$.

In the rank-one case $r=1$, we give canonical representatives and
determine which modules belong to each of the three
Gelfand--Tsetlin categories.
For arbitrary $r$, we provide a criterion for irreducibility
in terms of exterior powers of $C(x)$. For matrices defined over
a number field, this criterion yields a finite algorithm
for deciding irreducibility.

The paper is organized as follows. Section~\ref{sec-main} states the
main classification theorems. Section~\ref{sec-centralizer} identifies
the quotients $R_{\lambda,\chi}$ of $U_0$ with type-$D_4$
quantizations. Section~\ref{sec-GT} characterizes the three root
Gelfand--Tsetlin conditions. Section~\ref{sec-finite-length} establishes
a finite-length theorem, which is used to study localization and simple
socles in Section~\ref{sec-localization}. Section~\ref{sec-difference}
establishes the rational difference-system parametrization and
its cohomological interpretation. Section~\ref{sec-simplicity}
develops simplicity criteria and examples. The classification
theorems and the growth result are proved in
Section~\ref{sec-proof-main}.
Appendices~\ref{sec-algebra-check} and~\ref{sec-quartic-check}
verify the Racah relations for the Cartan centralizer and
the quartic presentation, respectively.

\medskip
\noindent{\it Acknowledgements.}  D.G. is partially supported by Simons Collaboration Grant 855678. J.T.H. is partially supported by the Army Research
Laboratory and the Army Research Office under grant number W911NF-24-1-0058.

\section{The classification theorem}
\label{sec-main}

\subsection{Notation and preliminaries} 
All vector spaces and algebras are over $\C$ unless otherwise
specified. Throughout, $\g=\slthree$, $\h$ is its diagonal
Cartan subalgebra, $U=U(\g)$, and $Q$ is the root lattice of $\g$. We write
$\varepsilon_i(H)=H_{ii}$ for $H\in\h$ and $i=1,2,3$.
A $\g$-module $M$ is a  \emph{weight module} if 
$M=\bigoplus_{\lambda\in\h^*}M_\lambda$, with no restriction on
$\dim M_\lambda$. The \emph{weight support} (or just support) of $M$ is
$\Supp M=\{\lambda\in\h^*:M_\lambda\ne0\}$.

For $1\leq i,j\leq3$, let $E_{ij}$ be the $3\times3$ elementary
matrix with $1$ in position $(i,j)$ and zeros elsewhere. Put
$d_i=E_{ii}-I/3$, $e_{ii}=d_i$, and $e_{ij}=E_{ij}$ for $i\ne j$.
Thus $d_1+d_2+d_3=0$. A standard fact is that $ Z(U)=\C[C_2,C_3]$, where  

\begin{equation}\label{eq-central-generators}
 C_2:=\sum_{i,j=1}^3e_{ij}e_{ji},\qquad
 C_3:=\sum_{i,j,k=1}^3e_{ij}e_{jk}e_{ki}.
\end{equation}

For $i<j$, let $J_{ij}$ be the Casimir element of the root
$\mathfrak{sl}_2$-subalgebra spanned by $e_{ij}$, $e_{ji}$, $d_i-d_j$,
normalized as
\begin{equation}\label{eq-root-casimirs}
 J_{ij}=e_{ij}e_{ji}+
 \frac{(d_i-d_j)^2-2(d_i-d_j)}4.
\end{equation}

Let $\Gamma_{ij}$ be the commutative subalgebra generated by
$U(\h)$, $Z(U)$, and $J_{ij}$. A module $M$ is
\emph{$\Gamma_{ij}$-Gelfand--Tsetlin} if $\Gamma_{ij}$ acts locally finitely on $M$.
Equivalently, $M=\bigoplus_{\mathfrak m} M[\mathfrak m]$,
where $\mathfrak m$ runs over the maximal ideals of $\Gamma_{ij}$ and
$$
 M[\mathfrak m]=\{v\in M:\mathfrak m^Nv=0
                     \text{ for some }N\geq1\}.
$$

The following lemma follows from the description of Gelfand--Tsetlin
subalgebras and the classification in \cite{FGR}.

\begin{lem}\label{lem-FGR-algebra}
For $i<j$, $\Gamma_{ij}$ is the image in $U$ of the
Gelfand--Tsetlin subalgebra of $U(\mathfrak{gl}_3)$ whose $\mathfrak{gl}_2$-block is indexed by $\{i,j\}$.
Consequently, up to a suitable Weyl-group twist, the simple
$\Gamma_{ij}$-Gelfand--Tsetlin modules are precisely the
simple Gelfand--Tsetlin modules classified in \cite{FGR}.
\end{lem}

Let $\cG_{\rm rt}$ denote the set of isomorphism classes of simple
weight modules which are $\Gamma_{ij}$-Gelfand--Tsetlin for at least
one pair $i<j$. The subscript ``$\rm rt$'' stands for ``root'',
since these modules are Gelfand--Tsetlin relative to at least one
of the three root $\mathfrak{sl}_2$-subalgebras.
By Lemma~\ref{lem-FGR-algebra} and the classification in \cite{FGR},
the modules in $\cG_{\rm rt}$ are explicitly described in terms
of Gelfand--Tsetlin tableaux, including those with
infinite-dimensional weight spaces.

\begin{defn}
    A simple weight module $M$ is called \emph{residual} if none of the three algebras $\Gamma_{ij}$ acts locally finitely on $M$. In particular, every root vector of $\mathfrak{sl}_3$ acts injectively and
$\Supp M=\lambda+Q$ for any $\lambda\in\Supp M$.
\end{defn}

An explicit parametrization of residual module will be provided in the next subsection.

\subsection{Residual module parametrization}
For a weight $\lambda\in\h^*$, write
$\bar\lambda=\lambda+Q\in\h^*/Q$ and $\lambda_i=\lambda(d_i)$ ($i=1,2,3$).
Given a central character $\chi$, put
$c_j=\chi(C_j)$ ($j=2,3$).  Define
\begin{align}
 f_\chi(z)&=z^3-\frac{c_2+2}{2}z-\frac{c_3}{3}+\frac{c_2}{2},
 \label{eq-central-cubic}\\
 q_{\lambda,\chi}(t)&=
 \left(t+\frac{\lambda_1-\lambda_2+1}{2}\right)
 f_\chi\left(t+\frac{1-\lambda_3}{2}\right).
 \label{eq-quartic}
\end{align}

For any monic polynomial $q$ of degree at least $4$, set
$$
 \rho=2q(-1/2),\qquad
 p(t)=\frac{-4q(t)q(-t-1)+\rho^2}{(1+2t)^2}
      =p_0(t^2)+t p_1(t^2).
$$

Note that $p(t)$ is indeed a polynomial since the numerator $-4q(t)q(-t-1)+\rho^2$  has a double zero at $t=-1/2$. Following ~\cite[Theorem~4.3]{Boddington}, let
$D(q)$ be the algebra generated by $u,v,w$ with relations
\begin{align}
 [u,v]&=2w+v,& [u,w]&=2vu+w+\rho,\label{eq-D-relations1}\\
 [v,w]&=-v^2-p_1(u),&
 w^2&=v^2u+vw+\rho v+p_0(u).\label{eq-D-relations2}
\end{align}

In the application to $\mathfrak{sl}_3$, the polynomial
$q=q_{\lambda,\chi}$ defined in \eqref{eq-quartic} is
quartic. Henceforth, $q$ is assumed to be a monic quartic,
except in Section~\ref{sec-finite-length},
Proposition~\ref{prop-generic-algebra}, Theorem~\ref{thm-socle}, and
Proposition~\ref{prop-matrices}, which hold for arbitrary
monic $q$ of degree at least $4$.

Henceforth, let $K=\C(x)$, $k=\C(x^2)$, and let
$\sigma,\iota$ be the automorphisms of $K$ defined by
$\sigma(f(x))=f(x-1)$ and $\iota(f(x))=f(-x)$.

Consider pairs $(r,C)$, where $r\geq1$ and
$C(x)\in\GL_r(K)$, satisfying the following conditions:
\begin{enumerate}
\item
\begin{equation}\label{eq-reflection-relation}
 C(x)C(1-x)=I_r.
\end{equation}
\item The semilinear operators
$$
 T f(x)=C(x)f(x-1),\qquad
 \mathsf R f(x)=f(-x)
$$
on $K^r$ have no common nonzero proper invariant
$K$-subspace. 
\end{enumerate}

Two such pairs $(r,C)$ and $(r',C')$ are equivalent if
$r=r'$ and
\begin{equation}\label{eq-even-gauge}
 C'(x)=G(x)^{-1}C(x)G(x-1)
 \quad\text{for some }G(x)\in\GL_r(k).
\end{equation}

Let $\cX$ denote the set of equivalence classes $[r,C]$
satisfying conditions (i) and (ii). By
Proposition~\ref{prop-matrices}, there is a bijection
$\cX\simeq\Irr\cQ$.

Fix $[r,C]\in\cX$ and a monic quartic $q$. Recall that 
$\rho=2q(-1/2)$. By 
\eqref{eq-reflection-relation}, the following formulas define
$\C$-linear operators $\mathsf U$ and $\mathsf V$ on $N_C=k^r$:
\begin{align}
 \mathsf U f(x)&=x^2f(x),\label{eq-U-action}\\
 \mathsf V f(x)&=
 \frac{q(-x)}{x(2x-1)}C(x)f(x-1)
 +\frac{q(x)}{x(2x+1)}C(x+1)^{-1}f(x+1)
 +\frac{2\rho}{1-4x^2}f(x).
 \label{eq-V-action}
\end{align}

Note that the set $\cX$ is independent of $q$. For each monic quartic $q$,
let $\cX_q\subseteq\cX$ consist of the classes $[r,C]$
satisfying
\begin{equation}\label{eq-rational-tests}
 \ker(\mathsf V-\mathsf U-z)=0,
 \qquad
 \ker(\mathsf V+\mathsf U-z)=0
 \qquad\text{for all }z\in\C.
\end{equation}

As we will see in Theorem~\ref{thm-uniformity},
the two conditions characterize when the corresponding
module is not $\Gamma_{13}$- or
$\Gamma_{23}$-Gelfand--Tsetlin, respectively.
They are invariant under the transformations in
\eqref{eq-even-gauge}, so $\cX_q$ is well defined.
For $q=q_{\lambda,\chi}$, the set $\cX_q$
parametrizes the residual simple weight modules with central
character $\chi$ and nonzero $\lambda$-weight space.

Recall that the degree-zero component of  $U=\bigoplus_{\beta\in Q}U_\beta$ is
$$
 U_0=\{a\in U:[H,a]=0\text{ for every }H\in\h\},
$$
 the centralizer of $\h$ in $U$. For a weight $\lambda$
and a central character $\chi$, define the quotient
$$
 R_{\lambda,\chi}=
 U_0/\langle H-\lambda(H),\ C_2-c_2,\ C_3-c_3:H\in\h\rangle.
$$

By Proposition~\ref{prop-quartic}, we have
$D(q_{\lambda,\chi})\simeq R_{\lambda,\chi}$.
For $q=q_{\lambda,\chi}$ and $[r,C]\in\cX$,
the operators $\mathsf U$ and $\mathsf V$ defined in
\eqref{eq-U-action}--\eqref{eq-V-action}, together with
$\mathsf W=\tfrac12(\mathsf U\mathsf V-\mathsf V\mathsf U-\mathsf V)$,
define a $D(q)$-module structure on $N_C=k^r$.
Hence $N_C$ is also an $R_{\lambda,\chi}$-module. 

For a simple
$R_{\lambda,\chi}$-module $Y$, let $L_{\lambda,\chi}(Y)$
denote the unique simple quotient of $U\otimes_{U_0}Y$. Details about 
this construction can be found  in
Proposition~\ref{prop-reconstruction}.

\begin{thm}\label{thm-uniformity}
Fix $\lambda\in\h^*$ and a central character $\chi$, and let
$q=q_{\lambda,\chi}$. Let $S=\C[J_{12}]\setminus\{0\}$, viewed in
$R_{\lambda,\chi}$. The map
$$
 M\longmapsto S^{-1}M_\lambda
$$
is a bijection from the isomorphism classes of simple weight
$U$-modules $M$ with central character $\chi$, $M_\lambda\ne0$, and
which are not $\Gamma_{12}$-Gelfand--Tsetlin, to the set
$\Irr\cQ\simeq\cX$.
If $[r,C]\in\cX$ is the class corresponding to
$S^{-1}M_\lambda$, $M$ is
$\Gamma_{13}$-Gelfand--Tsetlin (respectively,
$\Gamma_{23}$-Gelfand--Tsetlin) if and only if
$$
\ker(\mathsf V-\mathsf U-z)\ne0
\quad\text{(respectively, }
\ker(\mathsf V+\mathsf U-z)\ne0\text{)}
$$
for some $z\in\C$.
\end{thm}

In the following theorem for each $\bar\lambda\in\h^*/Q$, we fix a representative
$\lambda\in\bar\lambda$. 
\begin{thm}\label{thm-classification}
A complete set of isomorphism classes of simple weight
$\slthree$-modules is
$$
 \cG_{\rm rt}\ \sqcup\
 \bigsqcup_{\bar\lambda\in\h^*/Q}
 \ \bigsqcup_{\chi\in\Specm Z(U)}
 \cX_{q_{\lambda,\chi}}.
$$

For each $[r,C]\in\cX_{q_{\lambda,\chi}}$, the corresponding
simple weight module is, up to isomorphism,
\begin{equation}\label{eq-reconstruction-main}
 M(\bar\lambda,\chi,C)=L_{\lambda,\chi}
 \left(\soc_{R_{\lambda,\chi}}N_C\right).
\end{equation}

The socle is nonzero, simple, and contained in every nonzero
$R_{\lambda,\chi}$-submodule of $N_C$.

For every residual simple weight module $M$ and every
$\lambda\in\Supp M$, with $\bar\lambda=\lambda+Q\in\h^*/Q$, we have
$$
 \Supp M=\bar\lambda,\qquad
 \dim M_\mu=\aleph_0\quad(\mu\in\bar\lambda),\qquad
 \GK_U M=3.
$$

Moreover, all six root vectors of $\slthree$ act injectively on $M$. Two modules $M(\bar\lambda,\chi,C)$ and
$M(\bar\lambda',\chi',C')$ are isomorphic if and only if
$\bar\lambda=\bar\lambda'$, $\chi=\chi'$, and
$[r,C]=[r',C']$ in $\cX$.
\end{thm}

\begin{rmk}\label{rmk-noncanonical}
For a residual module $M$ with $\Supp M=\bar\lambda$,
the class $[r,C]$ in Theorem~\ref{thm-classification}
is determined by the localization of $M_\lambda$.
Replacing $\lambda$ by $\lambda+\beta$, $\beta\in Q$,
amounts to using the weight space $M_{\lambda+\beta}$
instead. This may change the corresponding matrix class
$[r,C]$, but the
isomorphism class of $M$ remains unchanged.
\end{rmk}

\begin{cor}\label{cor-GT-intersections}
Let $M$ be a simple weight $\mathfrak{sl}_3$-module.
\begin{enumerate}
\item If $M$ is Gelfand--Tsetlin for two distinct root
$\mathfrak{sl}_2$-subalgebras, then all its weight spaces are finite
dimensional. In particular, $M$ is Gelfand--Tsetlin for all three
root subalgebras.
\item If $M$ corresponds to $[r,C]$ under
Theorem~\ref{thm-uniformity} and $r\geq3$, then $M$ is residual.
\end{enumerate}
\end{cor}

\begin{figure}[H]
\centering
\begin{tikzpicture}[
    x=0.70cm, y=0.70cm,
    every node/.style={inner sep=0pt, align=center},
    triangle edge/.style={draw=outline, line width=0.65pt},
    gt label/.style={font=\large}
]
   
    \pgfmathsetmacro{\triheight}{4*sqrt(3)}
    \pgfmathsetmacro{\tipheight}{1.95*sqrt(3)}

    \coordinate (A1) at (-6.05,0);
    \coordinate (B1) at ( 1.95,0);
    \coordinate (C1) at (-2.05,\triheight);

    \coordinate (A2) at (-1.95,0);
    \coordinate (B2) at ( 6.05,0);
    \coordinate (C2) at ( 2.05,\triheight);

    \coordinate (A3) at (-4,{\tipheight-\triheight});
    \coordinate (B3) at ( 4,{\tipheight-\triheight});
    \coordinate (C3) at ( 0,\tipheight);

    \fill[trianglefill] (A1)--(B1)--(C1)--cycle;
    \fill[trianglefill] (A2)--(B2)--(C2)--cycle;
    \fill[trianglefill] (A3)--(B3)--(C3)--cycle;
    \fill[overlapfill]  (A2)--(B1)--(C3)--cycle;

    \draw[triangle edge] (A1)--(B1)--(C1)--cycle;
    \draw[triangle edge] (A2)--(B2)--(C2)--cycle;
    \draw[triangle edge] (A3)--(B3)--(C3)--cycle;

    \node[font=\Large] at (0,6.65)
        {Residual\\modules};

    \node[gt label] at (-3.23,2.35) {$\cG_{12}$};
    \node[gt label] at ( 3.23,2.35) {$\cG_{13}$};
    \node[gt label] at ( 0,-1.95)  {$\cG_{23}$};

    \node[
    align=center,
    font=\footnotesize] at (0,0.56)
    {Finite weight\\
     multiplicities};

\end{tikzpicture}
\caption{Diagram of simple weight
$\mathfrak{sl}_3$-modules.}
\label{fig-GT-classes}
\end{figure}
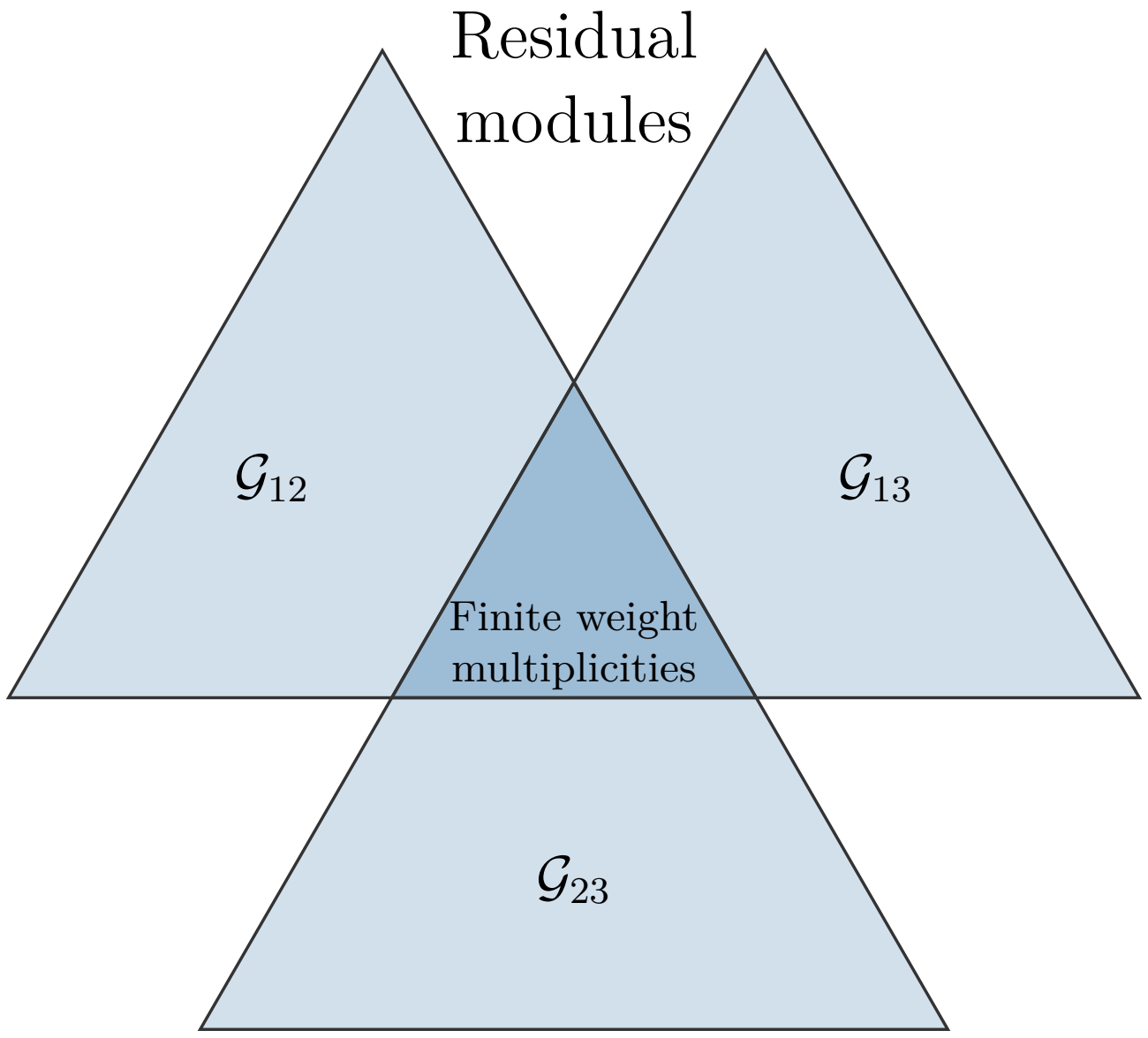

For $i<j$, let $\cG_{ij}$ denote the set of isomorphism classes of
simple $\Gamma_{ij}$-Gelfand--Tsetlin modules. Figure~\ref{fig-GT-classes}
illustrates Corollary~\ref{cor-GT-intersections}(i): the three
pairwise intersections coincide with the common intersection
$\cG_{12}\cap\cG_{13}\cap\cG_{23}$, which consists precisely of the
classes of simple weight modules with finite weight multiplicities.
The complement of $\cG_{\rm rt}=\cG_{12}\cup\cG_{13}\cup\cG_{23}$
consists of the classes of residual modules.

\section{The centralizer of \texorpdfstring{$\h$}{h} and the quotients \texorpdfstring{$R_{\lambda,\chi}$}{R(lambda,chi)}}
\label{sec-centralizer}

We recall the following standard weight-space construction fact. 

\begin{prop}\label{prop-reconstruction}
For fixed $\lambda,\chi$, the functor $M\mapsto M_\lambda$ induces a
bijection on isomorphism classes of simple weight $U$-modules with central character
$\chi$ and $M_\lambda\ne0$, and of simple $R_{\lambda,\chi}$-modules.
Its inverse is the unique simple quotient
\begin{equation*}
 L_{\lambda,\chi}(V)=F(V)/\mathcal J(V),\qquad
 F(V)=U\otimes_{U_0}V,
\end{equation*}
where
\begin{equation}\label{eq-maximal-submodule}
 \mathcal J(V)_{\lambda+\beta}
 =\{w\in U_\beta\otimes_{U_0}V:U_{-\beta}w=0\}.
\end{equation}
\end{prop}

Recall that a filtration $V_\bullet$ of a module $V$ over a
filtered algebra $A$ is called good if it is exhaustive,
consists of finite-dimensional subspaces, satisfies
$A_iV_j\subseteq V_{i+j}$, and $\gr V$ is finitely
generated over $\gr A$.

\begin{prop}\label{prop-pbw}
Equip $R=R_{\lambda,\chi}$ with the quotient filtration induced
by the PBW filtration on $U$. Then $R$ is a filtered domain, and
\begin{equation}\label{eq-D4-graded}
 \gr R\simeq
 \C[a,b,p]/(p^2-ab(a+b)),\qquad
 \deg a=\deg b=2,\quad\deg p=3.
\end{equation}

In particular, $\GK R=2$ and every infinite-dimensional simple
$R$-module has GK dimension one and linear  growth with respect to any good filtration.
\end{prop}
\begin{proof}
In this proof we use some ideas from \cite{BFL} about the structure of $U_0$.

The adjoint action of $\h$ on $U$ is semisimple and preserves
the PBW filtration. Hence taking the degree-zero component
of the $Q$-grading commutes with passing to the associated
graded algebra, so $\gr U_0\simeq S(\g)_0$.

Let $h_1,h_2\in S(\g)$ be the principal symbols of $d_1,d_2$.
For $i\ne j$, let $x_{ij}\in S(\g)=\C[\g^*]$
denote the principal symbol of $e_{ij}$ under the
PBW filtration.  A monomial $\prod_{i\ne j}x_{ij}^{n_{ij}}$ has
$Q$-degree zero if and only if its exponents satisfy the three equations
$$
\sum_{j\ne i}n_{ij}=\sum_{j\ne i}n_{ji}
\qquad\text{for  }i=1,2,3.
$$

 Note that only two of these three equations are independent. Every monomial of $Q$-degree zero is a product of powers of
the following five monomials:
$$
\begin{aligned}
 a&=x_{12}x_{21}, & b&=x_{13}x_{31},
 & d&=x_{23}x_{32},\\
 p_+&=x_{12}x_{23}x_{31},
 & p_-&=x_{13}x_{32}x_{21}.
\end{aligned}
$$

The generators satisfy $p_+p_-=abd$, so there is a
surjective homomorphism
$$
 A:=\C[h_1,h_2,a,b,d,p_+,p_-]/(p_+p_--abd)
 \longrightarrow \gr U_0.
$$

To prove injectivity, observe that the relation $p_+p_-=abd$
allows every element of $A$ to be expressed as a
$\C[h_1,h_2]$-linear combination of monomials of the forms
$$
 a^ib^jd^kp_+^m\quad(m\geq0),\qquad
 a^ib^jd^kp_-^n\quad(n\geq1).
$$

Here all exponents are nonnegative integers.
Their images are distinct monomials in the variables $x_{ij}$
and hence are linearly independent over $\C[h_1,h_2]$.
Therefore the homomorphism is injective, and $ \gr U_0$ is isomorphic to $A$.
In particular, $\gr U_0$ is a six-dimensional integral domain.

In $R_{\lambda,\chi}$, we have $H=\lambda(H)$ for
$H\in\h$ and $C_i=c_i$ for $i=2,3$.
The principal symbols of the four defining relations,
considered successively, are
$$
h_1,\quad h_2,\quad 2(a+b+d),\quad 3(p_++p_-).
$$

The quotient of $\gr U_0$ by $(h_1,h_2)$ is a domain.
The further quotient by $(a+b+d)$ is
$$
\C[a,b,p_+,p_-]/(p_+p_-+ab(a+b)),
$$
which is also a domain. Since $p_++p_-$ is nonzero
in this quotient, the four principal symbols form
a regular sequence.

Recall that if $z$ is central in a filtered algebra $B$
and its principal symbol $\bar z$ is a nonzero divisor
in $\gr B$, then
$\gr(B/Bz)\simeq(\gr B)/(\bar z)$.
Applying this successively to the four defining relations
of $R_{\lambda,\chi}$ proves \eqref{eq-D4-graded},
with $p=p_+$.

By \eqref{eq-D4-graded}, $\gr R$ is a domain of Krull
dimension two. Hence $R$ is a domain and $\GK R=2$.
One easily checks that every unit of $R$ has filtration
degree zero. Hence $R^\times=\C^\times$, so $R$ is not
a division algebra.

Let $V\simeq R/I$ be a simple $R$-module, where
$I$ is a nonzero maximal left ideal. Choose $0\ne z\in I$
and let $\bar z$ be its principal symbol.
Since $\gr R$ is a commutative domain, $\gr(R/Rz)\simeq\gr R/(\bar z)$,
which has Krull dimension at most one. Consequently,
$\GK V\leq1$. If $V$ is infinite-dimensional, then
$\GK V=1$.

Let $V_\bullet$ be a good filtration of $V$. Since $\GK V=1$, the Hilbert--Serre theorem
\cite[Theorem~11.1]{AtiyahMacdonald}
implies that there exist constants $c,C>0$ such that
$$
cn\leq\dim_\C V_n\leq Cn
$$
for all sufficiently large $n$.
\end{proof}

\begin{prop}\label{prop-quartic}
Let $q=q_{\lambda,\chi}$ be given by \eqref{eq-quartic}.
There is an isomorphism $D(q)\to R_{\lambda,\chi}$ given by
\begin{equation}\label{eq-D4-map}
\begin{aligned}
 u&\longmapsto J_{12}+\frac14,\\
 v&\longmapsto J_{13}-J_{23},\\
 w&\longmapsto [J_{12},J_{13}]
                   -\frac12(J_{13}-J_{23}).
\end{aligned}
\end{equation}
	Under this isomorphism, we also have
\begin{equation}\label{eq-triality}
\begin{aligned}
 \frac{v-u}{2}
 +\frac{2c_2+1+\sum_{i=1}^3\lambda_i^2}{8}
 &\longmapsto J_{13},\\
 -\frac{v+u}{2}
 +\frac{2c_2+1+\sum_{i=1}^3\lambda_i^2}{8}
 &\longmapsto J_{23}.
\end{aligned}
\end{equation}
Moreover, in $R_{\lambda,\chi}$ we have
\begin{equation}\label{eq-sum-J}
 J_{12}+J_{13}+J_{23}
 =\frac{c_2}{2}+\frac14\sum_{i=1}^3\lambda_i^2.
\end{equation}
\end{prop}

\begin{proof}

Equations \eqref{eq-central-generators} and \eqref{eq-root-casimirs}
imply \eqref{eq-sum-J}, so
$J_{13}-J_{23}=J_{12}+2J_{13}
-\frac12(c_2+\frac12\sum_i\lambda_i^2)$.
The Racah relations for $J_{12}$ and $J_{13}$ are verified in
Appendix~\ref{sec-algebra-check}. Using these relations,
Appendix~\ref{sec-quartic-check} verifies the defining relations
of $D(q)$ for the images in \eqref{eq-D4-map}.
The monomials $v^i w^\epsilon u^j$, with $i,j\geq0$ and
$\epsilon\in\{0,1\}$, form a $\C$-basis of $D(q)$
\cite[Proposition~2.5(i)]{Hartwig}. Their images have
$\C$-linearly independent principal symbols in \eqref{eq-D4-graded}
and generate $R_{\lambda,\chi}$. Thus the homomorphism is an
isomorphism. Solving \eqref{eq-D4-map} and \eqref{eq-sum-J} for
$J_{13},J_{23}$ proves \eqref{eq-triality}. \end{proof}

For a central character $\chi$, choose a highest weight $\Lambda$
whose simple highest weight module has central character $\chi$, and
write
$$
 \Lambda+\varepsilon_1-\varepsilon_3
 =m_1\varepsilon_1+m_2\varepsilon_2+m_3\varepsilon_3
$$
with $\sum_i m_i=0$. By  the Harish--Chandra isomorphism, another choice of highest
weight $\Lambda'$ with the same central character $\chi$ corresponds to a permutation of $(m_1,m_2,m_3)$.

\begin{prop}\label{prop-HC-quartic}
With the  notation as above,
\begin{equation}\label{eq-HC-central-values}
 c_2=m_1^2+m_2^2+m_3^2-2,
 \qquad
 c_3=3m_1m_2m_3+\frac32c_2,
\end{equation}
and
\begin{equation}\label{eq-fchi-factor}
 f_\chi(z)=(z-m_1)(z-m_2)(z-m_3).
\end{equation}
Consequently the four roots of $q_{\lambda,\chi}$ are
\begin{equation}\label{eq-quartic-roots}
 r_0=-\frac{\lambda_1-\lambda_2+1}{2},
 \qquad
 r_i=m_i-\frac{1-\lambda_3}{2}\quad(1\leq i\leq3).
\end{equation}
Moreover, every monic quartic equals $q_{\lambda,\chi}$ for some
weight $\lambda$ and central character $\chi$.
\end{prop}
\begin{proof}
Evaluating $C_2$ and $C_3$ on a highest weight vector  gives the formulas  \eqref{eq-HC-central-values}. 
Using that 
$\sum_i m_i=0$ and substituting \eqref{eq-HC-central-values} into
\eqref{eq-central-cubic} gives \eqref{eq-fchi-factor}.
The formula \eqref{eq-quartic-roots} now follows
from \eqref{eq-quartic}.

Conversely, let $q$ be a monic quartic with roots
$r_0,r_1,r_2,r_3$, counted with multiplicity. Put
$s=(r_1+r_2+r_3)/3$ and choose $\lambda$ such that
$\lambda_1-\lambda_2=-2r_0-1$ and $\lambda_3=1+2s$.
By the Harish--Chandra isomorphism, there is a central
character $\chi$ with parameters $m_i=r_i-s$ ($i=1,2,3$).
Then \eqref{eq-quartic-roots} gives $q=q_{\lambda,\chi}$.
\end{proof}

\begin{cor}\label{cor-same-quartic}
Suppose $q_{\lambda,\chi}=q_{\lambda',\chi'}$.
Then there is a bijection between the isomorphism classes of
simple weight modules with central character $\chi$ and
nonzero $\lambda$-weight space, and those with central
character $\chi'$ and nonzero $\lambda'$-weight space.
If $M$ and $M'$ correspond under this bijection, then
$M$ is $\Gamma_{ij}$-Gelfand--Tsetlin if and only if
$M'$ is $\Gamma_{ij}$-Gelfand--Tsetlin, for each $i<j$.
\end{cor}
\begin{proof}
By Proposition~\ref{prop-quartic}, both
$R_{\lambda,\chi}$ and $R_{\lambda',\chi'}$
are isomorphic to $D(q)$.
The stated bijection follows from
Proposition~\ref{prop-reconstruction}.
Under these isomorphisms, $J_{12}$ corresponds to
$u-\frac14$, while $J_{13}$ and $J_{23}$
correspond to $\frac12(v-u)$ and $-\frac12(v+u)$,
respectively, up to additive scalars.
Hence the last
assertion follows from Lemma~\ref{lem-torsion}.
\end{proof}

\begin{ex}\label{ex-same-quartic}
Let $\chi_0$ be the central character of the trivial
$U$-module and take $\lambda=0$. Since
$\chi_0(C_2)=\chi_0(C_3)=0$, we obtain
$$
 q(t)=(t-1/2)(t+1/2)^2(t+3/2).
$$

Depending on the choice of the distinguished root $r_0$,
Proposition~\ref{prop-HC-quartic} yields the following
weights and central characters:
$$
\begin{array}{c|c|c|c}
 r_0&(\lambda_1,\lambda_2,\lambda_3)&(c_2,c_3)&(m_1,m_2,m_3)\\ \hline
 -1/2&(0,0,0)&(0,0)&(1,0,-1)\\[2pt]
  1/2&(-2/3,4/3,-2/3)&(-4/3,-20/9)&(1/3,1/3,-2/3)\\[2pt]
 -3/2&(2/3,-4/3,2/3)&(-4/3,-16/9)&(2/3,-1/3,-1/3).
\end{array}
$$

Thus $D(q)$ is isomorphic to three quotients
$R_{\lambda,\chi}$ corresponding to three distinct
central characters $\chi$, one regular and two singular.

By Corollary~\ref{cor-same-quartic}, the trivial
$U$-module corresponds to simple weight modules
with these central characters $\chi$ and weights $\lambda$ specified
in the second and third rows. Each of these modules
has a one-dimensional weight space at the indicated
weight and is infinite-dimensional, since
finite-dimensional simple $U$-modules have regular
central characters.
\end{ex}

\section{The three Gelfand--Tsetlin conditions}
\label{sec-GT}

\begin{lem}\label{lem-torsion}
Fix $i<j$ and a central character $\chi$.
For every $\lambda\in\h^*$ and every
$R_{\lambda,\chi}$-module $V$, set
$$
T_{ij}(V)=\{v\in V:p(J_{ij})v=0
                   \text{ for some }0\ne p\in\C[t]\}.
$$
Then $T_{ij}(V)$ is an $R_{\lambda,\chi}$-submodule.

For a simple weight $U$-module $M$ with central
character $\chi$, the following conditions are equivalent:
\begin{enumerate}
\item $M$ is $\Gamma_{ij}$-Gelfand--Tsetlin;
\item there exist $\mu\in\Supp M$ and $0\ne v\in M_\mu$
      such that $J_{ij}v=zv$ for some $z\in\C$;
\item $T_{ij}(M_\mu)\ne0$ for some $\mu\in\Supp M$;
\item $T_{ij}(M_\mu)\ne0$ for every $\mu\in\Supp M$.
\end{enumerate}
\end{lem}
\begin{proof}
Write $e=e_{ij}$, $f=e_{ji}$, $h_0=d_i-d_j$, and
$\s=\langle e,f,h_0\rangle\simeq\mathfrak{sl}_2$.
Let $W$ be a weight $U$-module and $0\ne v\in W_\mu$
with $\dim\C[J_{ij}]v<\infty$. We show that
$\dim\C[J_{ij}]uv<\infty$ for every $u\in U$.

Set $E=\C[J_{ij}]v$. The identities
$$
ef=J_{ij}-\frac{h_0^2-2h_0}{4},\qquad
fe=J_{ij}-\frac{h_0^2+2h_0}{4},
$$
together with $J_{ij}\in Z(U(\s))$ and the PBW theorem,
imply that, for $m\in\Z$,
$$
(U(\s)v)_{\mu(h_0)+2m}=
\begin{cases}
e^m E,&m\geq0,\\
f^{-m}E,&m<0.
\end{cases}
$$

Here the subscripts denote $h_0$-eigenspaces. In particular, each such eigenspace is finite dimensional. Let $U_n$ be the subspace of $U$ consisting of elements of PBW degree at most $n$.
The adjoint action of $\s$ preserves $U_n$. Equip $U_n\otimes_\C U(\s)v$ with the
tensor-product $\s$-action, i.e.,
$$
X\cdot(b\otimes z)=[X,b]\otimes z+b\otimes Xz
\qquad (X\in\s).
$$

The multiplication map
$$
U_n\otimes_\C U(\s)v\longrightarrow W,
\qquad b\otimes z\longmapsto bz
$$
is an $\s$-module homomorphism. Thus $U_nU(\s)v$ is an
$\s$-submodule of $W$. Its $h_0$-eigenspaces are finite
dimensional, since $U_n$ has finitely many $h_0$-weights
and each $h_0$-eigenspace of $U(\s)v$ is finite dimensional.
As $[h_0,J_{ij}]=0$, each such eigenspace is
$J_{ij}$-invariant. Consequently,
$\dim\C[J_{ij}]uv<\infty$ for every $u\in U_n$, hence for every $u\in U$ as well.

For any $R_{\lambda,\chi}$-module $V$, the induced module
$F(V)=U\otimes_{U_0}V$ is a weight $U$-module with
$F(V)_\lambda\simeq V$. Thus, if $v\in T_{ij}(V)$
and $b\in R_{\lambda,\chi}$, the preceding argument
implies $bv\in T_{ij}(V)$. Since $T_{ij}(V)$ is a
vector subspace, it is an $R_{\lambda,\chi}$-submodule.

Now let $M$ be a simple weight $U$-module with central
character $\chi$. If (iii) holds, choose
$0\ne v\in T_{ij}(M_\mu)$. Since $Uv=M$, the preceding
argument shows that $\dim\C[J_{ij}]w<\infty$ for every
$w\in M$.

For any finite sum of weight vectors
$m=\sum_{k=1}^r m_k$, the subspace $\sum_{k=1}^r\C[J_{ij}]m_k$
is finite dimensional and $\Gamma_{ij}$-stable,
since $J_{ij}$ commutes with $\h$ and $Z(U)$ acts
by $\chi$. Thus (i) holds.

Conversely, (i) implies that $\C[J_{ij}]v$ is finite
dimensional for every $v\in M$, so (iv) holds.
Clearly, (iv) implies (iii). Finally, every nonzero
finite-dimensional $J_{ij}$-stable subspace of
$M_\mu$ contains an eigenvector, proving
(iii)$\Rightarrow$(ii). The implication (ii)$\Rightarrow$(iii) is immediate.
\end{proof}

\begin{cor}\label{cor-residual}
Let $M$ be a simple weight $U$-module. The following
conditions are equivalent:
\begin{enumerate}
\item $M$ is not $\Gamma_{ij}$-Gelfand--Tsetlin for any $i<j$;
\item for some $\lambda\in\Supp M$, the $\C[J_{ij}]$-module
$M_\lambda$ is torsion-free for every $i<j$;
\item for every $\lambda\in\Supp M$, the $\C[J_{ij}]$-module
$M_\lambda$ is torsion-free for every $i<j$.
\end{enumerate}
If these conditions hold, every $e_{ij}$ ($i\ne j$)
acts injectively on $M$. Furthermore, for every
$\lambda\in\Supp M$,
$$
\Supp M=\lambda+Q,
\qquad
\dim_\C M_\mu=\aleph_0
\quad\text{for all }\mu\in\Supp M.
$$
\end{cor}

\begin{proof}
The equivalence follows from Lemma~\ref{lem-torsion}.
Suppose that $e_{ij}$ is not injective for some $i\ne j$.
Since $e_{ij}$ maps weight vectors to weight vectors,
there is $0\ne v\in M_\mu$ with $e_{ij}v=0$.
The relation $[e_{ij},e_{ji}]=d_i-d_j$ implies that
$v$ is an eigenvector of $J_{ij}$ if $i<j$, and of
$J_{ji}$ if $j<i$. This contradicts (iii), so every
root vector acts injectively on $M$.

For $\mu\in\Supp M$ and $i\ne j$, injectivity of $e_{ij}$
implies $e_{ij}M_\mu\ne0$, so
$\mu+\varepsilon_i-\varepsilon_j\in\Supp M$.
Since the roots $\varepsilon_i-\varepsilon_j$ generate $Q$,
we obtain $\mu+Q\subseteq\Supp M$.
Conversely, $U=\bigoplus_{\beta\in Q}U_\beta$ and
$M=Uv$ for any $0\ne v\in M_\mu$, so
$\Supp M\subseteq\mu+Q$.

For each $\nu\in\Supp M$, the space $M_\nu$ is infinite
dimensional. Otherwise, $J_{12}$ would have an eigenvector
in $M_\nu$, contradicting (iii).
Since $M=Uv$ for any $0\ne v\in M$ and $U$ has a
countable PBW basis, $M_\nu$ has at most countable
dimension. Hence $\dim_\C M_\nu=\aleph_0$.
\end{proof}
For fixed $\lambda,\chi$, Propositions~\ref{prop-reconstruction}
and~\ref{prop-quartic}, together with Lemma~\ref{lem-torsion},
show that $M\mapsto M_\lambda$ induces a bijection between isomorphism classes of simple
$\Gamma_{12}$-Gelfand--Tsetlin weight $U$-modules $M$
with central character $\chi$ and $M_\lambda\ne0$,
and those of simple $D(q_{\lambda,\chi})$-modules
locally finite over $\C[u]$.
Similarly, the $\Gamma_{13}$- and $\Gamma_{23}$-Gelfand--Tsetlin
conditions correspond to local finiteness over
$\C[v-u]$ and $\C[v+u]$, respectively.

\section{Finite length \texorpdfstring{$D(q)$}{D(q)}-modules}
\label{sec-finite-length}

Throughout this section, $q$ denotes an arbitrary monic
polynomial of degree at least $4$, and $D(q)$ is defined
by \eqref{eq-D-relations1}--\eqref{eq-D-relations2}.
We prove the following finite-length result.

\begin{prop}\label{prop-finite-length}
Let $q$ be a monic polynomial of degree at least $4$, and let $M$ be a finitely generated left
$D(q)$-module such that
$$
 \dim_{\C(u)}\bigl(\C(u)\otimes_{\C[u]}M\bigr)<\infty.
$$
Then $M$ has finite length.
\end{prop}

For the proof we first transfer the problem to the Morita equivalent
flag order $F(q)$. Recall that $K=\C(x)$, $k=\C(x^2)$, $\sigma(f(x))=f(x-1)$, and
$\iota(f(x))=f(-x)$. Let
$$
 B=K[T,T^{-1};\sigma],\qquad Tf=\sigma(f)T\quad(f\in K),
$$
and let $\sharp$ be the automorphism of $B$ of order two defined by
$x^\sharp=-x$ and $T^\sharp=T^{-1}$. Form the skew group algebra
$$
 \mathscr B=B\rtimes\langle\tau\rangle,
 \qquad \tau^2=1,\quad \tau b\tau=b^\sharp\quad(b\in B),
$$
and set $e=(1+\tau)/2$. Thus $\tau f\tau=\iota(f)$ for $f\in K$, and
the group $\langle T,\tau\rangle\simeq\Z\rtimes\Z_2$ is a basis of
$\mathscr B$ as a left $K$-vector space. These algebras are studied
further in Sections~\ref{sec-localization} and~\ref{sec-difference}.

By \cite[Theorem~1.1]{Hartwig}, there is an injective algebra
homomorphism $\phi:D(q)\to B^\sharp$ with $\phi(u)=x^2$.
Following \cite[Section~4]{Hartwig}, where the shift $T$ is denoted
by $\delta$, let
$$
 s_1=\frac{1}{2x}(1-\tau),\qquad
 s_0=\frac{1}{2x+1}(1-T^{-1}\tau),
$$
and let $F(q)$ be the subalgebra of $\mathscr B$ generated by $x$,
$s_1$, and $q(x)s_0$. By \cite[Lemma~4.1]{Hartwig}, $F(q)$ is also
generated by $x$, $s_1$, and $\phi(D(q))e$. For a left
$F(q)$-module $N$, we call $\dim_K(K\otimes_{\C[x]}N)$ the
\emph{rank} of $N$.

\begin{prop}\label{prop-morita}
The idempotent $e$ belongs to $F(q)$, we have $F(q)eF(q)=F(q)$, and
$a\mapsto\phi(a)e$ is an isomorphism $D(q)\to eF(q)e$. Consequently,
$N\mapsto eN$ is an equivalence from the category of left
$F(q)$-modules to the category of left $D(q)$-modules. A left
$F(q)$-module $N$ is finitely generated (respectively, has finite
length) if and only if the $D(q)$-module $eN$ is finitely generated
(respectively, has finite length), and
\begin{equation}\label{eq-rank-comparison}
 \dim_{\C(u)}\bigl(\C(u)\otimes_{\C[u]}eN\bigr)
 =\dim_K\bigl(K\otimes_{\C[x]}N\bigr).
\end{equation}

In particular, Proposition~\ref{prop-finite-length} is equivalent to the
corresponding statement for $F(q)$,
Proposition~\ref{prop-finite-length-F} below.
\end{prop}
\begin{proof}
We have $e=s_1x$ and $1=e+xes_1$, so $e\in F(q)$ and
$F(q)eF(q)=F(q)$. Since $F(q)$ is generated by $x$, $s_1$, and
$\phi(D(q))e$, we have $eF(q)e=\phi(D(q))e$ by
\cite[Lemma~2.5]{Webster}; see \cite[Section~4]{Hartwig}. The
standard Morita theorem for a full idempotent gives the stated
equivalence, and every equivalence of module categories preserves
finite generation and length.

To prove \eqref{eq-rank-comparison}, put
$N'=K\otimes_{\C[x]}N=k\otimes_{\C[x^2]}N$. Since $\tau$ commutes
with $x^2$, it acts on $N'$, and $eN'=k\otimes_{\C[x^2]}eN$. As $u$
acts on $eN$ by $\phi(u)e=x^2e$, the left-hand side of
\eqref{eq-rank-comparison} equals $\dim_keN'$. The relation
$xe=(1-e)x$ shows that multiplication by $x$, which is invertible on
$N'$, is a $k$-linear isomorphism $eN'\to(1-e)N'$. Hence
$\dim_kN'=2\dim_keN'$. On the other hand, $\dim_kN'=2\dim_KN'$.
\end{proof}

It remains to prove the finite-length result for $F(q)$.
Proposition~\ref{prop-torsion} treats modules which are torsion over
$\C[x]$, and Lemmas~\ref{lem-polynomials} and~\ref{lem-lattice}
reduce the finite-rank case to the torsion case.

\begin{lem}\label{lem-translations}
The algebra $F(q)$ contains $\tau$ and the elements
$$
 \theta_+=q(-x)T,\qquad \theta_-=q(x)T^{-1}.
$$

They satisfy
\begin{align}
 \theta_+f&=\sigma(f)\,\theta_+,&
 \theta_-f&=\sigma^{-1}(f)\,\theta_- \qquad(f\in K),\label{eq-semilinear}\\
 \theta_-\theta_+&=q(x)q(-x-1),&
 \theta_+\theta_-&=q(-x)q(x-1).\label{eq-products}
\end{align}

For any left $F(q)$-module $M$, the operators $\theta_\pm$ extend by
semilinearity to invertible operators on $K\otimes_{\C[x]}M$.
\end{lem}

\begin{proof}
The identities
$$
 \tau=1-2xs_1,\qquad q(x)T^{-1}\tau=q(x)-(2x+1)\,q(x)s_0
$$
show that $\tau$ and $q(x)T^{-1}\tau$ belong to $F(q)$. Hence
$$
 \bigl(q(x)T^{-1}\tau\bigr)\tau=\theta_-,\qquad
 \tau\bigl(q(x)T^{-1}\tau\bigr)=\theta_+
$$
belong to $F(q)$. Equations \eqref{eq-semilinear} and
\eqref{eq-products} follow from multiplication in the skew group
algebra $\mathscr B$. The semilinearity relations give well-defined
extensions
$\theta_\pm(f\otimes m)=\sigma^{\pm1}(f)\otimes\theta_\pm m$ to the
rational localization. Both products in \eqref{eq-products} act there
as multiplication by nonzero elements of $K$, so both extended
operators are invertible.
\end{proof}

\begin{prop}\label{prop-torsion}
Every finitely generated left $F(q)$-module which is torsion over
$\C[x]$ has finite length.
\end{prop}

\begin{proof}
By \cite[Section~4]{Hartwig}, $F(q)$ is a principal flag order in the
sense of Webster \cite[Definition~2.2]{Webster}, that is, a principal
Galois order \cite{HartwigPGO} over $\C[x]$ with respect to the group
$\langle T,\tau\rangle$, which acts on $\C$ by $T\cdot a=a+1$ and
$\tau\cdot a=-a$ with finite stabilizers. In particular, $F(q)$ is a
Galois order over $\C[x]$ in the sense of Futorny and Ovsienko
\cite{FO10}. Let $M$ be a finitely generated left $F(q)$-module which
is torsion over $\C[x]$. Then $M=\bigoplus_{a\in\C}M^a$, where
$M^a=\{m\in M:(x-a)^nm=0\text{ for some }n\geq1\}$. Since
$F(q)\subset\mathscr B$ and $M$ is finitely generated, the set of
$a$ with $M^a\ne0$ is contained in finitely many
$\langle T,\tau\rangle$-orbits, and since the stabilizers are finite,
$\dim_\C M^a<\infty$ for every $a\in\C$ by \cite{FO14}; see
\cite[Remark~2.7 and Proposition~2.11]{Webster}. By
\eqref{eq-semilinear}, we have $\theta_+M^a\subseteq M^{a+1}$ and
$\theta_-M^{a+1}\subseteq M^a$, and by \eqref{eq-products} both maps
are bijective unless $q(a)q(-a-1)=0$; the same holds for every
subquotient of $M$. Since $q(a)q(-a-1)=0$ for only finitely many
$a\in\C$, there is a finite set $\Sigma\subset\C$ such that
$(M')^b\ne0$ for some $b\in\Sigma$ whenever $M'$ is a nonzero
subquotient of $M$. Hence the length of $M$ is at most
$\sum_{b\in\Sigma}\dim_\C M^b<\infty$.
\end{proof}

\begin{lem}\label{lem-polynomials}
Let $a_+,a_-\in\C[x]$ be nonzero. There is a nonzero polynomial
$h\in\C[x]$, depending only on $a_+$ and $a_-$, such that every
nonzero polynomial $p\in\C[x]$ satisfying
\begin{equation}\label{eq-divisibilities}
 p\mid a_+\,\sigma(p),\qquad
 p\mid a_-\,\sigma^{-1}(p)
\end{equation}
divides $h$.
\end{lem}

\begin{proof}
For $0\ne f\in\C[x]$ and $c\in\C$, let $\operatorname{ord}_c(f)$
denote the multiplicity of $c$ as a root of $f$. Since
$\operatorname{ord}_c(\sigma^{\pm1}(p))=\operatorname{ord}_{c\mp1}(p)$,
the divisibilities \eqref{eq-divisibilities} imply
$$
 \operatorname{ord}_c(p)\leq
 \operatorname{ord}_c(a_+)+\operatorname{ord}_{c-1}(p),\qquad
 \operatorname{ord}_c(p)\leq
 \operatorname{ord}_c(a_-)+\operatorname{ord}_{c+1}(p).
$$

Since $p$ has only finitely many roots, iterating these inequalities
gives
\begin{equation}\label{eq-multiplicity-bound}
 \operatorname{ord}_c(p)\leq
 \min\Bigl\{
   \sum_{j\geq0}\operatorname{ord}_{c-j}(a_+),\,
   \sum_{j\geq0}\operatorname{ord}_{c+j}(a_-)
 \Bigr\}=:n_c,
\end{equation}
where both sums are finite. Note that only finitely many of the integers $n_c$ are nonzero. Indeed, if
$n_c>0$, there are a root $c_+$ of $a_+$, a root $c_-$ of $a_-$, and
integers $i,j\geq0$ such that
$$
 c_+=c-j,\qquad c_-=c+i.
$$

Thus $c_--c_+=i+j\in\Z_{\geq0}$. For a fixed pair $(c_+,c_-)$ with
$c_--c_+\in\Z_{\geq0}$, the possible values of $c$ belong to
$$
 \{c_+,c_++1,\ldots,c_-\}.
$$

There are only finitely many pairs of roots. Consequently,
$$
 h(x)=\prod_{c:\,n_c>0}(x-c)^{n_c}
$$
is a well-defined nonzero polynomial, with the empty product
interpreted as $1$. Equation \eqref{eq-multiplicity-bound} shows that
every $p$ satisfying \eqref{eq-divisibilities} divides $h$.
\end{proof}

\begin{lem}\label{lem-lattice}
Let $W$ be a finite-dimensional $K$-vector space, and let
$\theta_+,\theta_-$ be invertible additive maps on $W$ satisfying
$$
 \theta_\pm(fy)=\sigma^{\pm1}(f)\,\theta_\pm(y)
 \qquad(f\in K,\ y\in W).
$$

Fix a $K$-basis $b_1,\ldots,b_r$ of $W$, and put
$L=\C[x]b_1+\cdots+\C[x]b_r$. There exists $0\ne h\in\C[x]$ such that
$hL\subseteq N$ for every $\C[x]$-submodule $N\subseteq W$ with
$$
 KN=W,\qquad \theta_+N\subseteq N,\qquad \theta_-N\subseteq N.
$$

The polynomial $h$ depends only on $\theta_+,\theta_-$ and the chosen
basis. In particular, no finite-generation assumption on $N$ over
$\C[x]$ is required.
\end{lem}

\begin{proof}
The assertion is immediate if $W=0$, so assume $r>0$. Using the
chosen basis to identify $W$ with $K^r$, write
$$
 \theta_+y=A_+\,\sigma(y),\qquad
 \theta_-y=A_-\,\sigma^{-1}(y),
$$
where $A_+,A_-\in\GL_r(K)$ and $\sigma^{\pm1}$ act on $K^r$
entrywise. Choose nonzero polynomials $a_+,a_-\in\C[x]$ that clear
the denominators of the inverse matrices, so that $a_+A_+^{-1}$ and
$a_-A_-^{-1}$ have entries in $\C[x]$. It follows that
\begin{equation}\label{eq-lattice-inclusions}
 a_+L\subseteq A_+L,\qquad a_-L\subseteq A_-L.
\end{equation}

For a $\C[x]$-submodule $N$ as in the statement, consider the ideal
$$
 I_N=\{f\in\C[x]:fL\subseteq N\}.
$$

This ideal is nonzero. To see this, choose a $K$-basis of $W$ from
$N$, express each $b_i$ in that basis, and clear the finitely many
denominators. Let $p_N$ be the monic generator of $I_N$.

Since $p_NL\subseteq N$ and $\sigma(L)=L$, stability under $\theta_+$
gives
$$
 \sigma(p_N)A_+L=\theta_+(p_NL)\subseteq N.
$$

Together with \eqref{eq-lattice-inclusions}, this implies
$a_+\sigma(p_N)L\subseteq N$. Similarly,
$a_-\sigma^{-1}(p_N)L\subseteq N$. By the definition of $I_N$,
$$
 p_N\mid a_+\,\sigma(p_N),\qquad
 p_N\mid a_-\,\sigma^{-1}(p_N).
$$

Lemma~\ref{lem-polynomials} supplies a nonzero polynomial $h$,
independent of $N$, such that $p_N\mid h$. Therefore
$$
 hL\subseteq p_NL\subseteq N,
$$
as required.
\end{proof}

\begin{prop}\label{prop-finite-length-F}
Let $M$ be a finitely generated left $F(q)$-module such that
$$
 \dim_K(K\otimes_{\C[x]}M)<\infty.
$$

Then $M$ has finite length.
\end{prop}

\begin{proof}
We first recall that $F(q)$ is left noetherian. Let $n=\deg q$.
Assigning the degrees $\deg u=4$, $\deg v=2n-4$, and $\deg w=2n-2$
to the generators defines a filtration on $D(q)$ whose associated
graded algebra is commutative and generated by the symbols of
$u,v,w$; see \cite[Remark~2.3]{Hartwig}. Thus the associated graded
algebra is noetherian, and so is $D(q)$. The Morita equivalence between
$D(q)$ and $F(q)$ in Proposition~\ref{prop-morita} implies that
$F(q)$ is left noetherian. In particular, every $F(q)$-submodule of
$M$ is finitely generated.

Let $M_{\mathrm{tor}}$ be the $\C[x]$-torsion submodule of $M$. It is
an $F(q)$-submodule. Indeed, writing $\tilde f=\sigma^{-1}(\iota(f))$,
so that $\tilde f(x)=f(-x-1)$, the divided-difference identities are
$$
 s_1f=\iota(f)s_1+\frac{f-\iota(f)}{2x},\qquad
 q(x)s_0f=\tilde f\,q(x)s_0+q(x)\frac{f-\tilde f}{2x+1}
 \qquad(f\in\C[x]).
$$

The displayed quotients belong to $\C[x]$. If $0\ne f\in\C[x]$,
$m\in M$, and $fm=0$, these identities give
$$
 f\,\iota(f)\,s_1m=0,\qquad f\,\tilde f\,q(x)s_0m=0.
$$

Thus $M_{\mathrm{tor}}$ is stable under the generators $s_1$ and
$q(x)s_0$, as well as under $\C[x]$. It is finitely generated, so
Proposition~\ref{prop-torsion} gives finite length of
$M_{\mathrm{tor}}$. Moreover, $M/M_{\mathrm{tor}}$ is
$\C[x]$-torsion-free and has the same finite rank as $M$. It
therefore suffices to prove the theorem when $M$ is
$\C[x]$-torsion-free.

In this case, identify $M$ with its image in
$V=K\otimes_{\C[x]}M$. Consider any descending chain of
$F(q)$-submodules
$$
 M_0\supseteq M_1\supseteq M_2\supseteq\cdots
$$
of $M$. Since $V$ is finite-dimensional over $K$, the descending
chain of $K$-subspaces $KM_i$ stabilizes. Choose $i_0$ and a
$K$-subspace $W\subseteq V$ such that
$$
 KM_i=W\qquad(i\geq i_0).
$$

If $W=0$, then $M_i=0$ for every $i\geq i_0$, and the chain
stabilizes. Assume that $W\ne0$. The subspace $W$ is stable under the extended
operators $\theta_+,\theta_-$ from Lemma~\ref{lem-translations}.
Their restrictions to $W$ are injective semilinear maps and hence are
bijective, since $W$ is finite-dimensional over $K$. Choose a
$K$-basis $b_1,\ldots,b_r$ of $W$, and put
$L=\C[x]b_1+\cdots+\C[x]b_r$. Lemma~\ref{lem-lattice} gives a single
nonzero polynomial $h\in\C[x]$ such that
$$
 hL\subseteq M_i\qquad(i\geq i_0).
$$

Let
$$
 M'=F(q)(hL)=\sum_{j=1}^rF(q)(hb_j).
$$

Then $M'$ is a finitely generated $F(q)$-submodule of every $M_i$
with $i\geq i_0$, and $KM'=W$. Consequently, $M_{i_0}/M'$ is
$\C[x]$-torsion. It is also finitely generated, because $M_{i_0}$ is
finitely generated. Proposition~\ref{prop-torsion} therefore implies
that $M_{i_0}/M'$ has finite length. It follows that the descending chain
$$
 M_{i_0}/M'\supseteq M_{i_0+1}/M'\supseteq M_{i_0+2}/M'\supseteq\cdots
$$
stabilizes. Since $M'\subseteq M_i$ for every $i\geq i_0$, equality
of successive quotients implies equality of the corresponding
submodules. Thus the original chain stabilizes, and $M$ is artinian.
It is also noetherian, and therefore has finite length.
\end{proof}

\begin{proof}[Proof of Proposition~\ref{prop-finite-length}]
Let $M$ be as in the theorem. By Proposition~\ref{prop-morita},
$M\simeq eN$ for a finitely generated left $F(q)$-module $N$, which
has finite rank by \eqref{eq-rank-comparison}.
Proposition~\ref{prop-finite-length-F} shows that $N$ has finite length,
and hence so does $M$.
\end{proof}

\section{Localization and the simple socle}
\label{sec-localization}

Fix a monic polynomial $q$ of degree at least $4$. Recall that $K=\C(x)$, $k=\C(x^2)$, and
$\sigma(f(x))=f(x-1)$. Set
$$
B=K[T,T^{-1};\sigma],\qquad Tf(x)=f(x-1)T.
$$

The assignments $x\mapsto-x$ and $T\mapsto T^{-1}$
define an automorphism $\sharp$ of $B$ of order two,
with $\cQ=B^\sharp$. Henceforth, we write
$S=\C[u]\setminus\{0\}$, where $u$ is the generator
appearing in
\eqref{eq-D-relations1}--\eqref{eq-D-relations2}.

The field $K$ is a natural left $B$-module, with
$K\subset B$ acting by multiplication and
$(T\cdot f)(x)=f(x-1)$.
Recall also that $\rho=2q(-1/2)$.

\begin{prop}\label{prop-generic-algebra}
There is an algebra monomorphism $\phi:D(q)\to\cQ$
determined by
\begin{align}
 \phi(u)&=x^2,\notag\\
 \phi(v)&=\frac{q(-x)}{x(2x-1)}T+
          \frac{q(x)}{x(2x+1)}T^{-1}+
          \frac{2\rho}{1-4x^2}.
          \label{eq-generic-v}
\end{align}

Moreover, $\phi(w)=\frac12([\phi(u),\phi(v)]-\phi(v))$.
Identifying $D(q)$ with its image, we have
\begin{equation}\label{eq-generic-algebra}
 \cQ=kD(q)=D(q)k,
 \qquad S^{-1}D(q)=D(q)S^{-1}=\cQ.
\end{equation}

Thus $S$ is a left and a right Ore set.
The $D(q)$-action on $K$ induced by $\phi$
preserves the subspace $\C[x^2]$.
\end{prop}

\begin{proof}
The proposition follows from \cite[Theorem~1.1]{Hartwig}.
For the reader's convenience, we explain the identification
with our notation and verify the localization identities.

The defining relations of $D(q)$ coincide with those in
\cite[Definition~2.1]{Hartwig}, and the formulas for
$\phi(u),\phi(v)$ with \cite[(3.15)--(3.16)]{Hartwig},
where the shift $\delta$ is identified with $T$ and
the $S_2$-action with $\sharp$.
By \cite[Theorem~1.1]{Hartwig}, the map $\phi$ is
injective, $kD(q)=\cQ=D(q)k$, and $\C[x^2]$ is
stable under $D(q)$.

Since $\phi(u)=x^2$, we have $k=\C(u)$.
Hence every element of $\cQ$ can be written both as
a left and a right fraction with denominator in $S$.
In particular, for $a\in D(q)$ and $s\in S$, we can write
$$
s^{-1}a=bt^{-1},\qquad
as^{-1}=(t')^{-1}b',
\quad b,b'\in D(q),\quad t,t'\in S.
$$

Thus $at=sb$ and $t'a=b's$, verifying the right and
left Ore conditions, respectively. Consequently,
$S^{-1}D(q)=D(q)S^{-1}=\cQ$.
\end{proof}

Recall that a $D(q)$-module is \emph{$\C[u]$-torsion-free}
if every nonzero element of $\C[u]$ acts injectively. For an algebra $R$ and an $R$-module $W$, let $\soc_R W$ denote
the sum of all simple $R$-submodules of $W$.

\begin{thm}\label{thm-socle}
Let $q$ be a monic polynomial of degree at least $4$. The map $M\mapsto S^{-1}M$
induces a bijection between the isomorphism classes of
simple $\C[u]$-torsion-free $D(q)$-modules and those
of simple $\cQ$-modules. The inverse bijection is
given by $N\mapsto\soc_{D(q)}N$.

For every simple $\cQ$-module $N$, we have
$\dim_kN<\infty$, and $\soc_{D(q)}N$ is a simple
$D(q)$-submodule contained in every nonzero
$D(q)$-submodule of $N$.
\end{thm}
\begin{proof}
First, note that $\cQ$ is not a division algebra. Indeed, every
unit of $B$ has the form $f(x)T^m$, where
$f\in K^\times$ and $m\in\Z$.
Such a unit is fixed by $\sharp$ only if
$m=0$ and $f(-x)=f(x)$. Hence
$\cQ^\times=k^\times$.
Since $T+T^{-1}\in\cQ\setminus k$,
it is not invertible.

Let $N$ be a simple $\cQ$-module and choose $0\ne n\in N$.
Set $I=\Ann_{\cQ}(n)$. Then $I$ is a maximal left ideal
and $N\simeq\cQ/I$. Moreover, $I\ne0$, since otherwise $N\simeq\cQ$
would force $\cQ$ to be a division algebra.

Choose $0\ne c\in I$. 
Then $N\simeq\cQ/I$ is a quotient of $\cQ/\cQ c$,
and we claim that $\dim_k(\cQ/\cQ c)<\infty$.
Every $y\in B$ can be written uniquely as
$y=y_0+xy_1$ with $y_0,y_1\in\cQ$, namely
$$
y_0=\frac{y+y^\sharp}{2},\qquad
y_1=x^{-1}\,\frac{y-y^\sharp}{2}.
$$

Thus $B=\cQ\oplus x\cQ$ and, since $c\in\cQ$,
$Bc=\cQ c\oplus x\cQ c$. It follows that
$Bc\cap\cQ=\cQ c$, so the natural map
$\cQ/\cQ c\to B/Bc$ is injective.
Write $c=\sum_{i=\ell}^{\ell+d}c_iT^i$ with $c_i\in K$
and $c_\ell,c_{\ell+d}\ne0$. Since $c_\ell$ and
$c_{\ell+d}$ are invertible in $K$, the images of
$1,T,\ldots,T^{d-1}$ span $B/Bc$ as a left
$K$-vector space. Therefore
$\dim_k(\cQ/\cQ c)\leq\dim_k(B/Bc)=2\dim_K(B/Bc)\leq2d$,
and consequently $\dim_kN<\infty$.

The $D(q)$-module $D(q)n$ is finitely generated.
Since every $s\in S$ acts invertibly on $N$,
the inclusion $D(q)n\subseteq N$ extends to an
injective map $S^{-1}(D(q)n)\to N$, whose image is
$\cQ n=N$ because $\cQ=S^{-1}D(q)$.
Identifying $\C(u)$ with $k$ via $\phi(u)=x^2$, we obtain
$$
\dim_{\C(u)}\bigl(\C(u)\otimes_{\C[u]}D(q)n\bigr)
=\dim_kN<\infty.
$$

By Proposition~\ref{prop-finite-length}, the module
$D(q)n$ has finite length and therefore contains
a nonzero simple $D(q)$-submodule $M$.
Since every $s\in S$ acts invertibly on $N$,
the module $M$ is $\C[u]$-torsion-free, and
the inclusion $M\hookrightarrow N$ extends to an
injective $\cQ$-module homomorphism
$S^{-1}M\hookrightarrow N$.
The simplicity of $N$ implies that this map is an isomorphism.

Let $W$ be a nonzero $D(q)$-submodule of $N$.
Since $N$ is simple over $\cQ$ and
$\cQ=S^{-1}D(q)$, we have
$N=\cQ W=S^{-1}W$.
For any $0\ne m\in M$, write
$m=s^{-1}w$ with $s\in S$ and $w\in W$.
Then $0\ne sm=w\in M\cap W$.
Since $M$ is simple, $M\subseteq W$.
Thus $M$ is contained in every nonzero
$D(q)$-submodule of $N$, and
$\soc_{D(q)}N=M$.

Conversely, let $M$ be a simple $\C[u]$-torsion-free
$D(q)$-module. The localization map
$M\to S^{-1}M$ is a monomorphism.
Let $W$ be a nonzero $\cQ$-submodule of $S^{-1}M$,
and choose $0\ne s^{-1}m\in W$ with
$s\in S$ and $m\in M$.
Then $0\ne m=s(s^{-1}m)\in W\cap M$.
The simplicity of $M$ implies $M\subseteq W$,
hence $W=S^{-1}M$. Thus $S^{-1}M$ is simple.
Since $M$ is a simple $D(q)$-submodule of $S^{-1}M$,
the uniqueness established above implies that
$\soc_{D(q)}(S^{-1}M)=M$.
\end{proof}

\begin{cor}\label{cor-tests-on-generic}
Let $q$ be a monic quartic. Choose $\lambda\in\h^*$ and a central character $\chi$
such that $q=q_{\lambda,\chi}$, and identify
$R_{\lambda,\chi}$ with $D(q)$ by
Proposition~\ref{prop-quartic}.
Let $N$ be a simple $\cQ$-module and
$V=\soc_{D(q)}N$.
For each $J\in\{J_{13},J_{23}\}$, the $\C[J]$-module $V$
is torsion-free if and only if the $\C[J]$-module $N$
is torsion-free. In particular, the following conditions are
equivalent:
\begin{enumerate}
\item $V$ is torsion-free as a module over both
$\C[J_{13}]$ and $\C[J_{23}]$;
\item $N$ is torsion-free as a module over both
$\C[J_{13}]$ and $\C[J_{23}]$;
\item for every $z\in\C$,
$\ker_N(v-u-z)=\ker_N(v+u-z)=0$.
\end{enumerate}
\end{cor}
\begin{proof}
For $J\in\{J_{13},J_{23}\}$, set
$$
T_J(N)=\{n\in N:p(J)n=0
          \text{ for some }0\ne p\in\C[t]\}.
$$

By Lemma~\ref{lem-torsion}, $T_J(N)$ is a
$D(q)$-submodule of $N$. If $T_J(N)\ne0$,
Theorem~\ref{thm-socle} implies
$V\subseteq T_J(N)$, and hence $T_J(V)\ne0$.
Conversely, $T_J(V)\ne0$ implies $T_J(N)\ne0$
since $V\subseteq N$.
This proves the first assertion and
(i)$\Leftrightarrow$(ii).

The $\C[J]$-module $N$ has nonzero torsion
if and only if $J$ has an eigenvector in $N$. By \eqref{eq-triality}, $J_{13}$ and $J_{23}$ differ
from nonzero scalar multiples of $v-u$ and $v+u$,
respectively, by additive scalars.
Thus (ii)$\Leftrightarrow$(iii).
\end{proof}

\begin{ex}\label{ex-GT-Hartwig}
Using the notation of \cite[Section~4.3]{FGR},
let $M$ be the $\mathfrak{gl}_3$-module with tableau basis
$\{\mathcal T_{r,s,t}:(r,s,t)\in\Z^3\}$, where
$$
\mathcal T_{r,s,t}=
\begin{tikzpicture}[baseline=(current bounding box.center),
 x=3em,y=1.7em,every node/.style={draw,minimum width=3em,
 minimum height=1.7em,inner sep=1pt}]
\node at (0,0) {$1$}; \node at (1,0) {$0$}; \node at (2,0) {$-1$};
\node at (0.5,-1) {$\frac13+r$}; \node at (1.5,-1) {$\frac23+s$};
\node at (1,-2) {$1+t$};
\end{tikzpicture},
\qquad (r,s,t)\in\Z^3.
$$

All differences between entries in adjacent rows are
nonintegral, so $M$ is simple by
\cite[Corollary~4.26]{FGR}. Since $I_3$ acts by a scalar,
$M$ remains simple upon restriction to $\slthree$.
The weight of $\mathcal T_{r,s,t}$, in $d_i$-coordinates,
is $(t,r+s-t,-r-s)$. Hence $\Supp M=Q$ and
$\dim_\C M_\mu=\aleph_0$ for every $\mu\in Q$.

The top row gives $(m_1,m_2,m_3)=(1,0,-1)$.
By \eqref{eq-HC-central-values},
$\chi(C_2)=\chi(C_3)=0$, and the quartic evaluated at the zero weight
 is
$$
q(t)=\left(t-\frac12\right)
     \left(t+\frac12\right)^2
     \left(t+\frac32\right).
$$

Put for convenience $T_n=\mathcal T_{n,-n,0}$ and $x_n=n-\frac16$.
Then $M_0=\bigoplus_{n\in\Z}\C T_n$ is a simple
$D(q)$-module by Propositions~\ref{prop-reconstruction}
and~\ref{prop-quartic}.
Using the action formulas of \cite[Section~4.3]{FGR}
and the identification \eqref{eq-D4-map}, we obtain
\begin{equation}\label{eq-GT-example-action}
\begin{aligned}
uT_n&=x_n^2T_n,\\
vT_n&=\frac{x_n^2-\frac14}{2x_n}
\left(\left(x_n-\frac32\right)T_{n-1}
+\left(x_n+\frac32\right)T_{n+1}\right).
\end{aligned}
\end{equation}

We can  identify $M_0$ with a module of evaluation
functionals. For $\xi\in\C$, let
$\operatorname{ev}_\xi\in\C[x^2]^*$ be defined by
$\operatorname{ev}_\xi(f)=f(\xi)$.
The $D(q)$-action on $\C[x^2]$ from
Proposition~\ref{prop-generic-algebra} induces a left
action on its dual by
$$
(a\ell)(f)=\ell\bigl(\phi(a^*)f\bigr),
\qquad a\in D(q),\quad \ell\in\C[x^2]^*,
$$
where $*$ is the anti-involution defined by
$u^*=u$, $v^*=v$, and $w^*=-w-v$
(see \cite[(5.1)--(5.2)]{Hartwig}).

Since $\rho=0$, after substituting $x=x_n$ into
\eqref{eq-generic-v} we see  that
$\operatorname{ev}_{x_n}$ satisfies the same
formulas for $u$ and $v$ as $T_n$ in
\eqref{eq-GT-example-action}. The same holds for
$w$, since $w=\frac12([u,v]-v)$.
As the numbers $x_n^2$ are pairwise distinct,
the functionals $\operatorname{ev}_{x_n}$ are
linearly independent. Thus
$$
M_0\xrightarrow{\ \sim\ }
\bigoplus_{n\in\Z}\C\operatorname{ev}_{n-\frac16},
\qquad T_n\longmapsto\operatorname{ev}_{n-\frac16}
$$
is an isomorphism of simple $D(q)$-modules.
This identifies $M_0$ with the evaluation module
$M_0(-\frac16+\Z)$ of \cite[(5.6)]{Hartwig}.
It is locally finite over $\C[u]$, since each
$\operatorname{ev}_{x_n}$ is a $u$-eigenvector.
\end{ex}

\section{Rational difference systems with reflection}
\label{sec-difference}

Recall from Section~\ref{sec-finite-length} that
$B=K[T,T^{-1};\sigma]$ and $\cQ=B^\sharp$.
Form the semidirect-product algebra (skew group algebra)
$$
 \mathscr B=B\rtimes\langle\tau\rangle,
 \qquad \tau^2=1,\quad \tau b\tau=b^\sharp\quad(b\in B).
$$
and let $e=(1+\tau)/2$. Since $x^\sharp=-x$, we have
$xex^{-1}=1-e$. Thus $e$ is a {full idempotent}, meaning that
$\mathscr Be\mathscr B=\mathscr B$. The map $b\mapsto be$ identifies
$\cQ=B^\sharp$ with the  algebra $e\mathscr Be$.
The standard Morita theorem for a full idempotent therefore gives
an equivalence between the categories of left $\mathscr B$-modules
and left $\cQ$-modules. The equivalence functor is
$$
 \mathscr M\longmapsto\mathscr M^\tau
   =\{m\in\mathscr M:\tau m=m\},
$$
since $e\mathscr M=\mathscr M^\tau$.

\begin{prop}\label{prop-matrices}
Let $[r,C]\in\cX$. The operators
$$
 Tf(x)=C(x)f(x-1),\qquad \tau f(x)=f(-x)
$$
define a $\mathscr B$-module structure on $K^r$.
The $\tau$-fixed subspace $N_C=k^r\subset K^r$
is a simple $\cQ$-module under the induced action
of $\cQ=B^\sharp$.
For any monic polynomial $q$ of degree at least $4$, the elements $u,v\in D(q)\subset\cQ$
act on $N_C$ by \eqref{eq-U-action}--\eqref{eq-V-action}.
The map $[r,C]\mapsto[N_C]$ is a bijection
$\cX\xrightarrow{\sim}\Irr\cQ$.
\end{prop}

\begin{proof}
Let $\mathscr M$ be a left $\mathscr B$-module.
Since $K\subset\mathscr B$, the module $\mathscr M$
is a $K$-vector space. The operators $T$ and $\tau$
on $\mathscr M$ are invertible and satisfy
$$
 \begin{gathered}
 T(fm)=f(x-1)T(m),\qquad
 \tau(fm)=f(-x)\tau(m)
 \quad(f\in K,\ m\in\mathscr M),\\
 \tau^2=1,\qquad \tau T\tau=T^{-1}.
 \end{gathered}
$$
 
Conversely, these relations determine a
$\mathscr B$-module structure on a $K$-vector space.

Every $m\in\mathscr M$ can be written uniquely as
$m=a+xb$ with $a,b\in\mathscr M^\tau$. Explicitly:
$$
 a=\frac{m+\tau m}{2},\qquad
 b=\frac{m-\tau m}{2x}.
$$

Indeed, $a,b\in\mathscr M^\tau$, and $a$ and $xb$
belong to the $+1$ and $-1$ eigenspaces of $\tau$,
respectively. Consequently,
$$
 K\otimes_k\mathscr M^\tau\xrightarrow{\ \sim\ }\mathscr M,
 \qquad f\otimes m\longmapsto fm.
$$

Suppose now that $\mathscr M$ is simple.
By Morita equivalence, $\mathscr M^\tau$ is a
simple $\cQ$-module. Theorem~\ref{thm-socle}
implies that $\dim_k\mathscr M^\tau=r<\infty$.
Choose a $k$-basis of $\mathscr M^\tau$.
It is also a $K$-basis of $\mathscr M$.
Relative to this basis, we have
$$
 \tau f(x)=f(-x),\qquad
 Tf(x)=C(x)f(x-1)
$$
for some $C(x)\in\GL_r(K)$. The relation
$\tau T\tau=T^{-1}$ implies
$C(x)C(1-x)=I_r$.

A $K$-subspace $W\subseteq\mathscr M$ is a
$\mathscr B$-submodule if and only if it is invariant
under $T$ and $\tau$. Indeed, since $W$ is
finite-dimensional over $K$, the inclusion
$T(W)\subseteq W$ implies $T(W)=W$.
Therefore $\mathscr M$ is simple if and only if
$T$ and $\tau$ have no common nonzero proper
invariant $K$-subspace.

Let $\bf b$ and $\bf b'$ be two $k$-bases of
$\mathscr M^\tau$, written as row vectors.
Then ${\bf b'}={\bf b}G(x)$ for some $G(x)\in\GL_r(k)$.
Relative to the basis ${\bf b'}$, the matrix of $T$ is
$$
 C'(x)=G(x)^{-1}C(x)G(x-1).
$$

Conversely, any such matrix $G(x)$ defines an
isomorphism between the corresponding
$\mathscr B$-modules. This establishes the
equivalence relation \eqref{eq-even-gauge}.

Finally, every pair $(r,C)$ satisfying
conditions (i) and (ii) defines a simple
$\mathscr B$-module on $K^r$. Its $\tau$-fixed
subspace $N_C=k^r$ is therefore a simple
$\cQ$-module. Restricting the actions of
$u$ and $v$ in Proposition~\ref{prop-generic-algebra}
to $N_C$ gives \eqref{eq-U-action}--\eqref{eq-V-action}.
The asserted bijection now follows from the
Morita equivalence.
\end{proof}

\begin{rmk}
We have the following nonabelian cohomological interpretation
of the space of equivalence classes $[r,C]$ satisfying
\eqref{eq-reflection-relation} only.
Fix $r\geq1$ and let
$D_\infty=\langle t,s\mid s^2=1,\ sts=t^{-1}\rangle$
act on $K=\C(x)$ by
$t\cdot f(x)=f(x-1)$ and $s\cdot f(x)=f(-x)$.
The pair $(r,C)$ determines a class in
$H^1(D_\infty,\GL_r(K))$, represented by the cocycle
taking the values $C(x)$ and $I_r$ on $t$ and $s$,
respectively. Conversely, matrix Hilbert 90 allows the
value at $s$ of any cocycle to be changed to $I_r$
by a gauge transformation. The remaining cocycle relation
is \eqref{eq-reflection-relation}, and the remaining gauge
transformations belong to $\GL_r(k)$.
Thus, for each $r\geq1$, the space of equivalence classes
satisfying \eqref{eq-reflection-relation} is naturally
identified with $H^1(D_\infty,\GL_r(K))$.
The classes in $\cX$ correspond precisely to those
cohomology classes whose associated semilinear
representations are irreducible.
\end{rmk}

\section{Simplicity criteria}
\label{sec-simplicity}

We retain the notation of Section~\ref{sec-main}. In particular,
$K=\C(x)$ and $k=\C(x^2)$. We write
$(r,C)\sim(r,C')$ for the equivalence relation
\eqref{eq-even-gauge}. Throughout this section, a pair
$(r,C)$ satisfies \eqref{eq-reflection-relation}, but
condition~(ii) of Section~\ref{sec-main} is not assumed
unless stated otherwise. 

\subsection{Rank-one parameters}
For $a\in\C$, we write for convenience
$$
 u_a(x)=\frac{x-a}{x-1+a}.
$$

The group $\Z\rtimes\Z_2$ acts on $\C$ by
$$
 (n,\epsilon)\cdot a=(-1)^\epsilon a+n,
 \qquad n\in\Z,\quad \epsilon\in\{0,1\}.
$$

Fix a set $\mathcal C$ of representatives for the orbits
of $\Z\rtimes\Z_2$ on $\C\setminus\frac12\Z$.

\begin{prop}\label{prop-rank-one}
Every rank-one pair $(1,C)$ is similar to exactly one pair
$(1,f)$ with
\begin{equation}\label{eq-rank-one-form}
 f(x)=\varepsilon\left(\frac{x}{x-1}\right)^\delta
       \prod_{c\in\mathcal C}u_c(x)^{m_c},
 \qquad \varepsilon\in\{1,-1\},\quad
 \delta\in\{0,1\},\quad m_c\in\Z,
\end{equation}
where only finitely many $m_c$ are nonzero.
\end{prop}
\begin{proof}
Let $C\in K^\times$ satisfy $C(x)C(1-x)=1$.
If $C\ne-1$, then $C(x)=p(x)/p(1-x)$ with
$p=1+C$. For $C=-1$, take $p=x-\frac12$, and again  $C(x)=p(x)/p(1-x)$.
After writing $p$ as a quotient of products of linear factors,
we obtain
$$
 C(x)=\varepsilon\prod_a u_a(x)^{n_a},
 \qquad \varepsilon\in\{1,-1\},\quad n_a\in\Z,
$$
with finitely many nonzero exponents. The identities
$$
 u_{a+1}(x)=u_a(x)\frac{(x-1)^2-a^2}{x^2-a^2},
 \qquad u_{1-a}=u_a^{-1},
$$
imply $(1,u_{a+1})\sim(1,u_a)$ and
$(1,u_{-a})\sim(1,u_a^{-1})$.
Also $(1,u_0^2)\sim(1,1)$ and
$(1,u_{n+1/2})\sim(1,1)$ for $n\in\Z$.
Thus every pair is similar to one of the stated $(1,f)$.

Suppose $f$ and $f'$ are of the form
\eqref{eq-rank-one-form} and $(1,f)\sim(1,f')$.
Then
$$
 \frac{f'(x)}{f(x)}=\frac{G(x-1)}{G(x)}
 \qquad\text{for some }G\in k^\times.
$$

Since $G$ is rational,
$\lim_{x\to\infty}G(x-1)/G(x)=1$.
Therefore $\varepsilon'=\varepsilon$.
For each $c\in\mathcal C$, the sum of the orders of
$G(x-1)/G(x)$ at the points $c+\Z$ is zero.
The only factor in $f'/f$ having a zero or pole in
$c+\Z$ is $u_c^{m'_c-m_c}$, since
$c+\Z$ and $-c+\Z$ are disjoint. Hence
$m'_c=m_c$ for every $c\in\mathcal C$.
The similarity relation \((1,f)\sim(1,f')\) now reduces to
$$
 \left(\frac{x}{x-1}\right)^{\delta'-\delta}
 =\frac{G(x-1)}{G(x)}.
$$

Thus $x^{\delta'-\delta}G(x)$ is a rational periodic  function
and hence is constant. Since $G$ is even,
$\delta'=\delta$.
\end{proof}

Fix $\lambda\in\h^*$ and a central character $\chi$, let as usual
$q=q_{\lambda,\chi}$, and write
$q(t)=\prod_{i=0}^3(t-r_i)$, with roots listed with
multiplicity. 
For a rank-one pair $(1,f)$, let
$$
 M_f=L_{\lambda,\chi}\bigl(\soc_{D(q)}N_f\bigr),
 \qquad N_f=k.
$$

This is a simple weight module by Theorem~\ref{thm-uniformity}.
For $S\subseteq\{0,1,2,3\}$, put
$$
 f_S(x)=(-1)^{|S|}\prod_{i\in S}
                \frac{x-1-r_i}{x+r_i}.
$$

Since $u=J_{12}+\frac14$ acts on $N_f=k$ as multiplication
by $x^2$, it has no eigenvector in $N_f$.
By Theorem~\ref{thm-uniformity}, $M_f$ is never
$\Gamma_{12}$-Gelfand--Tsetlin.

\begin{prop}\label{prop-rank-one-GT}
The module $M_f$ is $\Gamma_{13}$-Gelfand--Tsetlin
if and only if $(1,f)\sim(1,f_S)$ for some $S$ of
even cardinality. It is $\Gamma_{23}$-Gelfand--Tsetlin
if and only if $(1,f)\sim(1,f_S)$ for some $S$ of
odd cardinality.
\end{prop}

\begin{proof}
By Theorem~\ref{thm-uniformity}, $M_f$ is
$\Gamma_{13}$-Gelfand--Tsetlin (respectively,
$\Gamma_{23}$-Gelfand--Tsetlin) if and only if
$v-u$ (respectively, $v+u$) has an eigenvector
in $N_f$. The actions of $u,v$
on $N_f$ are given by \eqref{eq-U-action}--\eqref{eq-V-action}.

Let $f=f_S$ and put $P_S(x)=q(-x)f_S(x)$.
Then $P_S$ is a polynomial of degree four with leading
coefficient $(-1)^{|S|}$, and
$P_S(\frac12)=q(-\frac12)=\rho/2$.
Since $f_S(x+1)f_S(-x)=1$, formula
\eqref{eq-V-action} implies
$$
 \mathsf V(1)=
 \frac{(2x+1)P_S(x)+(2x-1)P_S(-x)-2\rho x}
      {x(4x^2-1)}.
$$

The numerator is an odd polynomial vanishing at
$x=\frac12$. Hence it is divisible by $x(4x^2-1)$.
Therefore $\mathsf V(1)$ is an even
polynomial of degree two with leading coefficient
$(-1)^{|S|}$. Consequently,
$$
 (\mathsf V-(-1)^{|S|}\mathsf U)(1)\in\C.
$$

If $(1,f)\sim(1,f_S)$, then $N_f\simeq N_{f_S}$ so $M_f$ is $\Gamma_{13}$-Gelfand--Tsetlin if $|S|$ is even, and $\Gamma_{23}$-Gelfand--Tsetlin if $|S|$ is odd.

Conversely, suppose $(\mathsf V-\varepsilon\mathsf U)n=zn$
for some $0\ne n\in k$, $z\in\C$, and
$\varepsilon\in\{1,-1\}$. Let $s=v-\varepsilon u$.
By Propositions~\ref{prop-pbw} and~\ref{prop-quartic},
$$
 \gr D(q)\simeq
 \C[\bar u,\bar v,\bar w]/
 (\bar w^2-\bar u\bar v^2+\bar u^3).
$$

Substituting $\bar v=\bar s+\varepsilon\bar u$, we obtain
$$
 \gr D(q)\simeq
 \C[\bar u,\bar s,\bar w]/
 (\bar w^2-\bar u\bar s^2-2\varepsilon\bar u^2\bar s).
$$

This algebra is free over $\C[\bar u,\bar s]$ with
basis $\{1,\bar w\}$. Thus the monomials
$u^iw^e s^j$ ($i,j\geq0$, $e\in\{0,1\}$)
span $D(q)$. Since $sn=zn$,
$$
 D(q)n=\C[u]n+\C[u]wn\subset k.
$$

The $\C[u]$-module $D(q)n$ is finitely generated,
torsion-free, and of rank one. Since $\C[u]$ is a
principal ideal domain, there exists $g\in k^\times$
such that $D(q)n=g\C[u]$.
In the $k$-basis $\{g\}$ of $N_f$, the operators $v,w$
act on $g$ by $V(x^2)g,W(x^2)g$, respectively,
for some polynomials $V,W\in\C[t]$.
Let $\widetilde f$ be the scalar matrix of $T$
relative to this basis. Then $(1,f)\sim(1,\widetilde f)$.
In $B$, the formulas for $v$ and $w$ imply
$$
 T=\frac{(2x-1)((x+1)v+w)+\rho}{2q(-x)}.
$$

Hence
$$
 P(x):=q(-x)\widetilde f(x)
 =\frac{(2x-1)((x+1)V(x^2)+W(x^2))+\rho}{2}
 \in\C[x],\qquad P(1/2)=q(-1/2).
$$

Since $\widetilde f(x)\widetilde f(1-x)=1$,
$$
 P(x)P(1-x)=q(-x)q(x-1).
$$

It follows that $\deg P=4$. Comparing the multiplicities
of the roots in this identity, we obtain a subset
$S\subseteq\{0,1,2,3\}$ such that
$$
 P(x)=\eta\prod_{i\notin S}(x+r_i)
             \prod_{i\in S}(x-1-r_i),
 \qquad \eta\in\{1,-1\}.
$$

If $q(-1/2)\ne0$, evaluating at $x=1/2$ implies
$\eta=(-1)^{|S|}$. If $q(-1/2)=0$, at least one
$r_i=-1/2$. If $r_i=-1/2$, adding or removing $i$ from
$S$ leaves the product unchanged. Thus we may choose
$S$ so that $\eta=(-1)^{|S|}$.
Consequently, $P=q(-x)f_S$, which implies
$(1,f)\sim(1,f_S)$.

Write $f=P_0/Q_0$ with coprime polynomials $P_0,Q_0$.
The identity $f(x)f(1-x)=1$ implies
$\deg P_0=\deg Q_0$ and $f(\infty)\in\{1,-1\}$.
For every $h\in k^\times$,
$$
 \lim_{x\to\infty}\frac{h(x\pm1)}{h(x)}=1,
 \qquad
 \frac{q(\pm x)}{x(2x\pm1)}=\frac{x^2}{2}+O(x).
$$

Using \eqref{eq-V-action}, we obtain
$$
 \frac{(\mathsf Vh)(x)}{h(x)}
 =f(\infty)x^2+O(x).
$$

The equality $(\mathsf V-\varepsilon\mathsf U)h=zh$
then implies $\varepsilon=f(\infty)$ by comparing
the coefficients of $x^2$. Moreover, if
$\widetilde f(x)=G(x)^{-1}f(x)G(x-1)$, then
$\widetilde f(\infty)=f(\infty)$, since
$G(x-1)/G(x)\to1$ as $x\to\infty$.
Since $f_S(\infty)=(-1)^{|S|}$, we conclude that
$\varepsilon=(-1)^{|S|}$, as required.
\end{proof}

\begin{cor}\label{cor-rank-one-GT}
Let $f$ be written as in \eqref{eq-rank-one-form}.
The module $M_f$ is $\Gamma_{13}$-Gelfand--Tsetlin
(respectively, $\Gamma_{23}$-Gelfand--Tsetlin) if and only if
there is a subset $S\subseteq\{0,1,2,3\}$ of even
(respectively, odd) cardinality such that
$$
 \varepsilon=(-1)^{|S|},\qquad
 \delta\equiv\#\{i\in S:r_i\in\Z\}\pmod2,
$$
and, for every $c\in\mathcal C$,
$$
 m_c=\#\{i\in S:r_i-c\in\Z\}
       -\#\{i\in S:r_i+c\in\Z\}.
$$
\end{cor}
\begin{proof}
For each $i$, we have
$(1,u_{r_i+1})\sim(1,u_{r_i})$. Also,  $(1,u_0^2)\sim(1,1)$, and 
 $(1,u_{r_i})\sim(1,u_0)$ for  $r_i\in\Z$.
If $r_i\in\frac12\Z\setminus\Z$, then
$(1,u_{r_i})\sim(1,1)$.
For $c\in\mathcal C$, the conditions
$r_i-c\in\Z$ and $r_i+c\in\Z$ imply
$(1,u_{r_i})\sim(1,u_c)$ and
$(1,u_{r_i})\sim(1,u_c^{-1})$, respectively.
The stated formulas follow from Proposition~\ref{prop-rank-one-GT}
and the uniqueness assertion of Proposition~\ref{prop-rank-one}.
\end{proof}

\begin{ex}\label{ex-rank-one-equal}
Let $q(t)=t^4$. For $S=\emptyset$, we have $f_S=1$, while
$$
 f_{\{0,1\}}(x)=f_{\{0,2\}}(x)=\frac{(x-1)^2}{x^2}
 =\frac{g(x-1)}{g(x)},\qquad g(x)=x^2\in k^\times.
$$

Hence $(1,f_{\emptyset})\sim(1,f_{\{0,1\}})
\sim(1,f_{\{0,2\}})$. Thus \(M_{f_{\emptyset}}\), \(M_{f_{\{0,1\}}}\), and \(M_{f_{\{0,2\}}}\) are isomorphic \(\Gamma_{13}\)-Gelfand–Tsetlin modules.
\end{ex}

\begin{ex}\label{ex-rank-one-distinct}
Let
$$
 q(t)=t\left(t-\frac13\right)\left(t+\frac13\right)
              \left(t-\frac12\right),
 \quad(r_0,r_1,r_2,r_3)=\left(0,\frac13,-\frac13,\frac12\right).
$$

For $S=\{0,1,2\}$,
$$
 f_S(x)=-\frac{x-1}{x}
          \frac{(x-1)^2-\frac19}{x^2-\frac19}
       =f_{\{0\}}(x)\frac{g(x-1)}{g(x)},
 \qquad g(x)=x^2-\frac19.
$$

Thus $(1,f_{\{0,1,2\}})\sim(1,f_{\{0\}})$,
and the corresponding module is
$\Gamma_{23}$-Gelfand--Tsetlin.
For the even-cardinality subsets $\{0,1\}$ and $\{0,2\}$,
with $\frac13\in\mathcal C$, we obtain
$$
 (1,f_{\{0,1\}})\sim(1,u_0u_{1/3}),\qquad
 (1,f_{\{0,2\}})\sim(1,u_0u_{1/3}^{-1}).
$$

By the uniqueness assertion of Proposition~\ref{prop-rank-one},
these two pairs correspond to nonisomorphic
$\Gamma_{13}$-Gelfand--Tsetlin modules.
\end{ex}

\subsection{Simplicity in higher rank}

Let $C^\vee(x)=(C(x)^{\mathsf t})^{-1}$.
For $1\leq s\leq r$ and $B\in\GL_r(K)$, let
$B^{[s]}(x)$ be the matrix of $s\times s$ minors
of $B(x)$:
$$
 B^{[s]}_{I,J}(x)=\det B(x)_{I,J},\qquad
 I,J\subseteq\{1,\ldots,r\},\quad |I|=|J|=s.
$$

Let $e_1,\ldots,e_r$ be the standard basis of $K^r$.
We identify $\bigwedge^s K^r$ with $K^{\binom rs}$
using the ordered basis
$(e_{i_1}\wedge\cdots\wedge e_{i_s})_{1\le i_1<\cdots<i_s\le r}$,
where the index tuples are ordered lexicographically.
Thus $B^{[s]}$ is the matrix of the induced linear map
$\bigwedge^s B$ on $\bigwedge^s K^r$ in this basis.

For a matrix $A$ with entries in $K$, let $d_A\in\C[x]$ be the
monic least common denominator of its entries.
A vector $y\in\bigwedge^s K^r$ is \emph{decomposable}
if $y=v_1\wedge\cdots\wedge v_s$ for some $v_i\in K^r$.

\begin{thm}\label{thm-exterior-power}
For $r\geq2$, the pair $(r,C)$ does not satisfy condition~(ii) if and only if
there exist $1\leq s\leq\lfloor r/2\rfloor$,
$B\in\{C,C^\vee\}$, a monic divisor $p\mid d_{B^{[s]}}$,
$\varepsilon\in\{1,-1\}$, and a nonzero decomposable
vector $y\in\C[x^2]^{\binom rs}$ such that
\begin{equation}\label{eq-exterior-power-criterion}
 p(x)B^{[s]}(x)y(x-1)=\varepsilon p(1-x)y(x).
\end{equation}
When $2s=r$, it suffices to take $B=C$.
\end{thm}
\begin{proof}
Suppose condition~(ii) fails. Choose a nonzero proper
$K$-subspace $W\subset K^r$ invariant under $T$ and
$\mathsf R$. Let $W^\perp=\{z\in K^r:z^{\mathsf t}v=0
\text{ for all }v\in W\}$.
If $\dim_KW>r/2$, then $W^\perp$ is invariant under
$z(x)\mapsto C^\vee(x)z(x-1)$ and $\mathsf R$,
and has dimension $r-\dim_KW$. Therefore, with
$B=C$ or $B=C^\vee$, we may assume
$\dim_KW=s\leq\lfloor r/2\rfloor$.
When $2s=r$, we may take $B=C$.

The space $\bigwedge^sW$ is one-dimensional and invariant
under the induced operators. Choose $0\ne v\in\bigwedge^sW$.
If $v+\mathsf Rv\ne0$, set $y=v+\mathsf Rv$.
Otherwise, set $y=xv$. Then $\mathsf Ry=y$.
Multiplying $y$ by a suitable element of $k^\times$,
we may assume $y\in\C[x^2]^{\binom rs}$ and that its
coordinates have no common nonconstant divisor.
The resulting vector $y$ is still  decomposable.

Since $W$ is invariant, there is $a\in K^\times$ such that
$$
 B^{[s]}(x)y(x-1)=a(x)y(x).
$$

The identities $\mathsf R T\mathsf R=T^{-1}$ and
$\mathsf Ry=y$ imply $a(x)a(1-x)=1$.
Set $d=d_{B^{[s]}}$. The coordinates of
$d(x)B^{[s]}(x)y(x-1)$ are polynomials in $x$.
Hence $d(x)a(x)y(x)$ has polynomial coordinates.
By the choice of $y$, we have $d(x)a(x)\in\C[x]$.
Write $a=b/p$ with coprime polynomials $b,p\in\C[x]$,
where $p$ is monic. Then $p\mid d$ and
$$
 b(x)b(1-x)=p(x)p(1-x).
$$

Since $b$ and $p$ are coprime, $b\mid p(1-x)$.
The displayed identity also implies $\deg b=\deg p$.
Thus $b(x)=\varepsilon p(1-x)$ for some
$\varepsilon\in\{1,-1\}$, proving
\eqref{eq-exterior-power-criterion}.

Conversely, suppose a nonzero decomposable vector $y$
satisfying \eqref{eq-exterior-power-criterion} exists.
Then the proper nonzero $K$-subspace
$$
 W=\{v\in K^r:v\wedge y=0\}
$$
is invariant under both  operators
$f(x)\mapsto B(x)f(x-1)$ and $f(x)\mapsto f(-x)$.
For $B=C$ this contradicts condition~(ii).
For $B=C^\vee$, the subspace $W^\perp$ is invariant
under $T$ and $\mathsf R$. Hence condition~(ii)
fails in either case.
\end{proof}

For $r=2$, let $a\in K$, $c\in K^\times$, and put
$$
 C_{a,c}(x)=\begin{pmatrix}
 a(x)&\dfrac{1-a(x)a(1-x)}{c(1-x)}\\[6pt]
 c(x)&-\dfrac{c(x)a(1-x)}{c(1-x)}
 \end{pmatrix}.
$$

This matrix satisfies \eqref{eq-reflection-relation}.
Conversely, if $C(x)=(c_{ij}(x))$ satisfies
\eqref{eq-reflection-relation} and $c_{21}=0$,
then $Ke_1$ is invariant under $T$ and $\mathsf R$.
If $c_{21}\ne0$, then $C=C_{a,c}$ for
$a=c_{11}$ and $c=c_{21}$.

\begin{cor}\label{cor-rank-two}
Let $C_{a,c}(x)$ be as above, 
where $a\in K$, $c\in K^\times$, and let 
$$
b(x)=\frac{1-a(x)a(1-x)}{c(1-x)},
\qquad
d(x)=-\frac{c(x)a(1-x)}{c(1-x)}.
$$
Then $(2,C_{a,c})$ satisfies condition~(ii) if and
only if $a(x)a(1-x)\ne1$ and the equation
\begin{equation}\label{eq-rank-two-riccati}
z(x)\bigl(a(x)+b(x)z(x-1)\bigr)
=c(x)+d(x)z(x-1)
\end{equation}
has no solution $z\in k$.
\end{cor}

\begin{proof}
For $r=2$, Theorem~\ref{thm-exterior-power} applies
with $s=1$. Every nonzero proper $K$-subspace of $K^2$
is either $Ke_2$ or $K(1,z)^{\mathsf t}$ for some
$z\in K$. The subspace $Ke_2$ is invariant under both
operators precisely when $b=0$, equivalently
$a(x)a(1-x)=1$. The subspace $K(1,z)^{\mathsf t}$
is invariant under $\mathsf R$ precisely when $z\in k$,
and under $T$ precisely when
\eqref{eq-rank-two-riccati} holds.
\end{proof}

\begin{cor}\label{cor-rank-three}
Let $r=3$ and write $C(x)=(c_{ij}(x))_{1\leq i,j\leq3}$.
Then $(3,C)$ satisfies condition~(ii) if and only if neither
of the following systems has a nonzero solution in $k^3$:
\begin{equation}\label{eq-rank-three-line}
 y_i(x)\bigl(C(x)y(x-1)\bigr)_j
 -y_j(x)\bigl(C(x)y(x-1)\bigr)_i=0,
 \qquad 1\leq i<j\leq3,
\end{equation}
and
\begin{equation}\label{eq-rank-three-plane}
 z_i(x-1)\bigl(C(x)^{\mathsf t}z(x)\bigr)_j
 -z_j(x-1)\bigl(C(x)^{\mathsf t}z(x)\bigr)_i=0,
 \qquad 1\leq i<j\leq3.
\end{equation}
Here $y=(y_1,y_2,y_3)^{\mathsf t}$ and
$z=(z_1,z_2,z_3)^{\mathsf t}$.
\end{cor}
\begin{proof}
Theorem~\ref{thm-exterior-power} applied with $s=1$
and $B=C$ or $C^\vee$ implies
\eqref{eq-rank-three-line} or \eqref{eq-rank-three-plane},
respectively. Conversely, if $0\ne y\in k^3$ satisfies
\eqref{eq-rank-three-line}, then $Ty\in Ky$ and
$\mathsf Ry=y$. Hence $Ky$ is invariant under both
operators. If $0\ne z\in k^3$ satisfies
\eqref{eq-rank-three-plane}, then
$C(x)^{\mathsf t}z(x)$ is a scalar multiple of $z(x-1)$.
Consequently,
$$
 W=\{v\in K^3:z(x)^{\mathsf t}v=0\}
$$
is invariant under $T$ and $\mathsf R$.
Thus condition~(ii) fails in either case.
\end{proof}

\begin{rmk}[Effectiveness]\label{rmk-effective}
When $C(x)$ is defined over a number field,
Theorem~\ref{thm-exterior-power} gives a finite algorithm
for deciding condition~(ii). Factoring the polynomials
$d_{B^{[s]}}$ over $\overline{\mathbb Q}$ gives all
possible monic divisors $p$. Thus the choices of
$s$, $B$, $\varepsilon$, and $p$ are finite. For each choice, the polynomial solution
space of \eqref{eq-exterior-power-criterion} can be
computed by \cite[Section~2]{AbramovBarkatou}, and the
even solutions are obtained by linear algebra.
Expressing $y$ in a basis of this space, the Pl\"ucker
relations become finitely many homogeneous quadratic
equations in its scalar coefficients. The existence
of a nonzero solution over $\C$ is decidable by
Gr\"obner bases \cite{CLO}. For $r=2$ or $3$, only
$s=1$ occurs, so the decomposability condition is
automatic.

This establishes decidability of condition~(ii);
a uniform decision procedure for the separate
eigenvector conditions \eqref{eq-rational-tests}
is not addressed here.
\end{rmk}

\subsection{Tensor modules}
\label{subsec-tensor-modules}
Let $D(2)$ be the algebra of polynomial differential operators on
$\C[t_1,t_2]$. Let $P$ and $V$ be simple weight modules over
$D(2)$ and $\mathfrak{gl}_2$, respectively. The tensor module
$T(P,V)=P\otimes V$ has an action of the Lie algebra of polynomial
vector fields on $\C[t_1,t_2]$, given by
$$
 (f\partial_j)(p\otimes v)=f\partial_jp\otimes v
 +\sum_{i=1}^2(\partial_i f)p\otimes E_{ij}v,
 \qquad f\in\C[t_1,t_2].
$$

Here $E_{ij}$ denotes the $(i,j)$-elementary matrix in
$\mathfrak{gl}_2$. We restrict this action to $\mathfrak{sl}_3$ by
$$
 e_{ij}\mapsto t_i\partial_j\ (i\ne j),\qquad
 e_{3i}\mapsto\partial_i,\qquad
 e_{i3}\mapsto-t_i(t_1\partial_1+t_2\partial_2),
 \quad i,j\in\{1,2\}.
$$

For more details, see for example  \cite{FLLZ,GS}.
Write $P=P_1\otimes P_2$, where each factor $P_i$ is one of
$$
 P^+=\C[t],\quad P^-=\C[t,t^{-1}]/\C[t],\quad
 P^\eta=t^\eta\C[t,t^{-1}]\quad(\eta\notin\Z).
$$

The modules $P^\eta$ are called cuspidal. A simple weight
$\mathfrak{gl}_2$-module is highest weight (respectively, lowest
weight) if it is generated by a weight vector annihilated by
$E_{12}$ (respectively, $E_{21}$); it is cuspidal if both
$E_{12}$ and $E_{21}$ act injectively.

\begin{prop}\label{prop-tensor-GT}
Suppose that $M=T(P,V)$ is simple as an $\mathfrak{sl}_3$-module.
Then
\begin{enumerate}
\item $M$ is $\Gamma_{13}$-Gelfand--Tsetlin if and only if
$P_1\simeq P^+$, or $P_2\simeq P^-$, or $V$ is highest weight.
\item $M$ is $\Gamma_{23}$-Gelfand--Tsetlin if and only if
$P_1\simeq P^-$, or $P_2\simeq P^+$, or $V$ is lowest weight.
\end{enumerate}

Moreover, $M$ is $\Gamma_{12}$-Gelfand--Tsetlin if and only if
its weight spaces are finite dimensional. This is equivalent to
$M$ being both $\Gamma_{13}$- and $\Gamma_{23}$-Gelfand--Tsetlin.
Consequently, $M$ is residual if and only if $P_1,P_2,V$
are all cuspidal.
\end{prop}

\begin{proof}
Choose a weight basis $\{v_i:i\in I\}$ of $V$, where
$I\subseteq\Z$ is an interval, and write
$$
 E_{11}v_i=(b+\mu+i)v_i,\qquad
 E_{22}v_i=(b-\mu-i)v_i.
$$

For $\lambda=(\lambda_1,\lambda_2,\lambda_3)\in\Supp M$,
let $\Sigma_j=\Supp P_j$. Then $M_\lambda$ has a basis
$\{y_i:i\in I_\lambda\}$, where
$$
 I_\lambda=\{i\in I:
 \lambda_1-b-\mu-i\in\Sigma_1,\quad
 \lambda_2-b+\mu+i\in\Sigma_2\}.
$$

This set is an interval. It is bounded from above precisely
when $P_1\simeq P^+$, $P_2\simeq P^-$, or $V$ is highest
weight. It is bounded from below precisely when
$P_1\simeq P^-$, $P_2\simeq P^+$, or $V$ is lowest weight.

Write $y_i=t_1^{m_i}t_2^{n_i}\otimes v_i$ and
$E_{12}v_i=\alpha_i v_{i+1}$,
$E_{21}v_i=\beta_i v_{i-1}$. Let $y_j=0$ if
$j\notin I_\lambda$. The action formulas and
\eqref{eq-root-casimirs} imply
$$
\begin{aligned}
 J_{12}y_i&=n_i\beta_i y_{i-1}+\xi_i y_i
                  +m_i\alpha_i y_{i+1},\\
 J_{13}y_i&=\xi'_i y_i-m_i\alpha_i y_{i+1},\\
 J_{23}y_i&=\xi''_i y_i-n_i\beta_i y_{i-1},
\end{aligned}
$$
for suitable scalars $\xi_i,\xi'_i,\xi''_i$.
Since $P_1,P_2,V$ are simple, we have
$m_i\alpha_i\ne0$ whenever $i+1\in I_\lambda$,
and $n_i\beta_i\ne0$ whenever $i-1\in I_\lambda$.

If $I_\lambda$ is bounded from above, $J_{13}$
acts locally finitely on $M_\lambda$.
Otherwise, let $0\ne v=\sum_{i=p}^q a_i y_i$,
where $a_pa_q\ne0$. The coefficient of $y_{q+n}$
in $J_{13}^n v$ is nonzero for every $n\ge0$.
Hence the vectors $J_{13}^n v$, $n\ge0$, are
linearly independent, so $J_{13}$ is not locally finite.

Similarly, $J_{23}$ acts locally finitely if
$I_\lambda$ is bounded from below. Otherwise,
the coefficient of $y_{p-n}$ in $J_{23}^n v$
is nonzero for every $n\ge0$, so $J_{23}$
is not locally finite.

If $I_\lambda$ is finite, $J_{12}$ acts locally
finitely. Otherwise, $I_\lambda$ is unbounded
from above or from below. In the first case,
the coefficient of $y_{q+n}$ in $J_{12}^n v$
is nonzero for every $n\ge0$. In the second
case, the same holds for the coefficient of
$y_{p-n}$. Hence $J_{12}$ is not locally finite.

Since the Cartan subalgebra acts diagonally and
$Z(U(\mathfrak{sl}_3))$ acts by scalars, the
Gelfand--Tsetlin conditions are equivalent to
local finiteness of the corresponding $J_{ij}$.
The assertions follow.
\end{proof}

In the next two examples, let
$V=V(a,b,\mu)=\bigoplus_{i\in\Z}\C v_i$ be the cuspidal
$\mathfrak{gl}_2$-module with
\begin{equation}\label{eq-tensor-source}
\begin{aligned}
 E_{11}v_i&=(b+\mu+i)v_i,&
 E_{22}v_i&=(b-\mu-i)v_i,\\
 E_{12}v_i&=v_{i+1},&
 E_{21}v_i&=\bigl(a-(\mu+i)(\mu+i-1)\bigr)v_{i-1},
\end{aligned}
\end{equation}
where $a\ne(\mu+i)(\mu+i-1)$ for all $i\in\Z$.
Its isomorphism class is determined by $a,b,\mu+\Z$.
For $P=P_1\otimes P_2$ we use parameters $\eta_1,\eta_2$,
with $\eta_1=0$ when $P_1=P^+$. The associated quartic is
$$
 q(t)=\Bigl(t+\mu+\tfrac{1+\eta_1-\eta_2}{2}\Bigr)
      \Bigl(t+3b-\tfrac{1-\eta_1-\eta_2}{2}\Bigr)
      \Bigl(\bigl(t+1+\tfrac{\eta_1+\eta_2}{2}\bigr)^2-a-\tfrac14\Bigr).
$$

Set $u=J_{12}+\frac14$, and let
$$
 N_\lambda=\C(u)\otimes_{\C[u]}M_\lambda,\quad
 \lambda=(\eta_1+b+\mu,\,\eta_2+b-\mu,\,
               -\eta_1-\eta_2-2b).
$$

Although $P$ and $V$ are simple, the tensor module
$T(P,V)$ need not be simple as an $\mathfrak{sl}_3$-module.
In the following examples, let $a=c(c-1)$. We assume
that $1,b,\mu,c,\eta$ are linearly independent over
$\mathbb Q$ in Example~\ref{ex-tensor-positive}, and that
$1,b,\mu,c,\eta_1,\eta_2$ are linearly independent over
$\mathbb Q$ in Example~\ref{ex-tensor-residual}.
These conditions ensure that $T(P,V)$ is simple.

In the second case, simplicity follows from
\cite[Theorem~3.2]{FLLZ}. In the first case, every
weight space is free of rank one over $\C[J_{12}]$.
For every weight $\nu$ in the support, the roots
$r_0,\ldots,r_3$ of $q_{\nu,\chi}$ satisfy
$r_i+r_j\notin\Z$ for all $i,j$ and
$r_i-r_j\notin\Z$ for $i\ne j$.
By Proposition~\ref{prop-morita} and \eqref{eq-products},
a nonzero finite-dimensional $R_{\nu,\chi}$-module
would force an integral sum or difference among these
roots. Thus each weight space is simple over
$R_{\nu,\chi}$, and the root-vector actions connect
the weight spaces, proving simplicity of $T(P,V)$.

We do not pursue necessary and sufficient conditions
for simplicity, as they are not needed here.

\begin{ex}\label{ex-tensor-positive}
Let $P_1=P^+$ and $P_2=P^\eta$, with $\eta\notin\Z$,
and take $\eta_1=0$, $\eta_2=\eta$.
By Proposition~\ref{prop-tensor-GT}, $M$ is
$\Gamma_{13}$-Gelfand--Tsetlin and belongs to neither
of the other two categories. The space $N_\lambda$
has $k$-basis $1\otimes t_2^\eta\otimes v_0$,
and its scalar matrix is
$$
 C(x)=\frac{q(x-1)}{q(-x)}=f_{\{0,1,2,3\}}(x).
$$
\end{ex}

\begin{ex}\label{ex-tensor-residual}
Let $P=P^{\eta_1}\otimes P^{\eta_2}$, where
$\eta_1,\eta_2\notin\Z$. By Proposition~\ref{prop-tensor-GT},
$M=T(P,V)$ is residual.

The space $N_\lambda$ has $k$-basis
$y_0,y_1$, where
$y_i=t_1^{\eta_1-i}t_2^{\eta_2+i}\otimes v_i$.
Let
$$
F(x)=\left(x+\mu+\frac{\eta_1-\eta_2-1}{2}\right)
\left[\left(x+\frac{\eta_1+\eta_2}{2}\right)^2-a-\frac14\right]
-\eta_1(2x-1)\left(x+\mu+\frac{1+\eta_1+\eta_2}{2}\right).
$$

The corresponding matrix is
\begin{equation}\label{eq-tensor-matrix}
 C(x)=\frac{x+3b-2+\frac{1+\eta_1+\eta_2}{2}}{q(-x)}
 \begin{pmatrix}
  F(x)&(\eta_2+1)\bigl(a-\mu(\mu+1)\bigr)(2x-1)\\
  -\eta_1(2x-1)&F(1-x)
 \end{pmatrix}.
\end{equation}

It satisfies $C(x)C(1-x)=I_2$.
\end{ex}

\begin{rmk}
The family in Example~\ref{ex-tensor-residual} was studied
in \cite{FLLZ,GuoLiu}. In the notation of
\cite[Section~3]{FLLZ}, the module is
$F_{2b}^{\alpha}(V)$, where
$\alpha=(\eta_1+b+\mu,\eta_2+b-\mu)$ and
$\lambda=\mu$. 
\end{rmk}

\section{Proofs of the classification theorems}
\label{sec-proof-main}

\begin{proof}[Proof of Theorem~\ref{thm-uniformity}]
Fix $\lambda,\chi$ as in the theorem and put
$q=q_{\lambda,\chi}$. Under the isomorphism
$D(q)\simeq R_{\lambda,\chi}$ of
Proposition~\ref{prop-quartic}, the multiplicative set
$S=\C[J_{12}]\setminus\{0\}$ corresponds to
$\C[u]\setminus\{0\}$, since $u$ maps to $J_{12}+1/4$.

Let $M$ be a simple weight $U$-module with central character
$\chi$ and $M_\lambda\ne0$. By
Proposition~\ref{prop-reconstruction}, $M_\lambda$ is a
simple $R_{\lambda,\chi}$-module.
Lemma~\ref{lem-torsion} implies that $M$ is not
$\Gamma_{12}$-Gelfand--Tsetlin if and only if
$M_\lambda$ is torsion-free over $\C[J_{12}]$,
or equivalently, over $\C[u]$.
By Theorem~\ref{thm-socle}, $S^{-1}M_\lambda$
is a simple $\cQ$-module. Proposition~\ref{prop-matrices}
then associates a unique class $[r,C]\in\cX$ with  $S^{-1}M_\lambda$.

Conversely, let $[r,C]\in\cX$ and let $N_C$ be the
corresponding simple $\cQ$-module.
By Theorem~\ref{thm-socle},
$V=\soc_{R_{\lambda,\chi}}N_C$ is a simple
$\C[u]$-torsion-free $R_{\lambda,\chi}$-module.
Hence $L_{\lambda,\chi}(V)$ is a simple weight
$U$-module with central character $\chi$ and
nonzero $\lambda$-weight space. By
Lemma~\ref{lem-torsion}, this module is not
$\Gamma_{12}$-Gelfand--Tsetlin.

Proposition~\ref{prop-reconstruction} and
Theorem~\ref{thm-socle} give
$$
 (L_{\lambda,\chi}(V))_\lambda\simeq V,
 \qquad S^{-1}V\simeq N_C.
$$

Conversely, for the original module $M$,
$$
 \soc_{R_{\lambda,\chi}}(S^{-1}M_\lambda)
 \simeq M_\lambda,\qquad
 L_{\lambda,\chi}(M_\lambda)\simeq M.
$$

These identities establish the claimed bijection. Under the isomorphism $D(q)\simeq R_{\lambda,\chi}$,
the elements $J_{13}$ and $J_{23}$ correspond to
$\frac12(v-u)$ and $-\frac12(v+u)$, respectively,
up to additive scalars.
By Lemma~\ref{lem-torsion} and
Corollary~\ref{cor-tests-on-generic}, $M$ is
$\Gamma_{13}$-Gelfand--Tsetlin if and only if
$\ker(\mathsf V-\mathsf U-z)\ne0$ for some $z\in\C$.
Similarly, $M$ is $\Gamma_{23}$-Gelfand--Tsetlin
if and only if
$\ker(\mathsf V+\mathsf U-z)\ne0$ for some $z\in\C$.
\end{proof}

\begin{proof}[Proof of Theorem~\ref{thm-classification}]
Let $M$ be a simple weight $U$-module. If $M$ is
$\Gamma_{ij}$-Gelfand--Tsetlin for some $i<j$, then
Lemma~\ref{lem-FGR-algebra} and the classification
in \cite{FGR} identifies $M$, up to a Weyl-group twist.

Suppose that $M$ is residual. By
Corollary~\ref{cor-residual}, $\Supp M=\bar\lambda$
for some $\bar\lambda\in\h^*/Q$, every root vector
of $\slthree$ acts injectively on $M$, and
$\dim_\C M_\mu=\aleph_0$ for all $\mu\in\bar\lambda$.
Let $\lambda\in\bar\lambda$ be the representative
fixed before the theorem, and let $\chi$ be the
central character of $M$.
Theorem~\ref{thm-uniformity} associates with $M$
a unique class $[r,C]\in\cX$.
Since $M$ is neither $\Gamma_{13}$- nor
$\Gamma_{23}$-Gelfand--Tsetlin, the eigenvector
criteria in that theorem imply
$[r,C]\in\cX_{q_{\lambda,\chi}}$.

Conversely, fix $\bar\lambda\in\h^*/Q$, a central
character $\chi$, and
$[r,C]\in\cX_{q_{\lambda,\chi}}$, where
$\lambda\in\bar\lambda$ is the chosen representative.
By Theorem~\ref{thm-uniformity}, the module
$M(\bar\lambda,\chi,C)$ in
\eqref{eq-reconstruction-main} is simple and residual.
The assertion about its $R_{\lambda,\chi}$-socle
follows from Theorem~\ref{thm-socle}.
The support coset and central character are
determined by $M$. For fixed $(\bar\lambda,\chi)$,
Theorem~\ref{thm-uniformity} determines a unique
class $[r,C]\in\cX$.
This proves the bijection between the residual
simple modules and the triples
$(\bar\lambda,\chi,[r,C])$.

We now prove that $\GK_U M=3$ for a residual simple
weight module $M$. Fix $\mu\in\Supp M$ and
$0\ne m\in M_\mu$. Let $U_n$ denote the subspace
of elements of PBW degree at most $n$, and set
$F_n=(U_nm)_\mu$.
By the simplicity of $M$ and the $Q$-grading of $U$,
we have $M=Um$, $M_\mu=U_0m$, and
$F_n=(U_n\cap U_0)m$.
Thus $F_\bullet$ is the good filtration of the
$R_{\mu,\chi}$-module $M_\mu$ induced by the PBW
filtration. Since $M_\mu$ is infinite dimensional, by 
Proposition~\ref{prop-pbw} there are constants
$a,b>0$ and $n_0\geq1$ such that
\begin{equation}\label{eq-growth-linear}
 an\leq\dim_\C F_n\leq bn
 \qquad(n\geq n_0).
\end{equation}

Let $\beta_1=\varepsilon_1-\varepsilon_2$ and
$\beta_2=\varepsilon_2-\varepsilon_3$ be the simple roots.
Every weight of $U_nm$ has the form
$\mu+k\beta_1+\ell\beta_2$, where
$k,\ell\in\Z$ and $|k|+|\ell|\leq2n$.

For any integers $k,\ell$, choose a product
$P_{k,\ell}$ of $|k|+|\ell|$ root vectors from
$\{e_{12},e_{21},e_{23},e_{32}\}$
having $Q$-degree $k\beta_1+\ell\beta_2$.
By Corollary~\ref{cor-residual},
$P_{k,\ell}$ acts injectively on $M$.

For $|k|+|\ell|\leq2n$, the operator
$P_{-k,-\ell}$ therefore defines an injection
$$
 (U_nm)_{\mu+k\beta_1+\ell\beta_2}
 \longrightarrow F_{3n}.
$$

By \eqref{eq-growth-linear},
$$
 \dim_\C (U_nm)_{\mu+k\beta_1+\ell\beta_2}
 \leq\dim_\C F_{3n}\leq3bn.
$$

Note that at most $(4n+1)^2$ pairs of integers
$(k,\ell)$ satisfy $|k|+|\ell|\leq2n$.
Summing over the weight spaces of $U_nm$ gives
$$
 \dim_\C U_nm\leq3bn(4n+1)^2.
$$

On the other hand, for $|k|+|\ell|\leq n$, the operator
$P_{k,\ell}$ defines an injection
$$
 F_n\longrightarrow
 (U_{2n}m)_{\mu+k\beta_1+\ell\beta_2}.
$$

Since $\beta_1,\beta_2$ form a $\Z$-basis of $Q$,
there are exactly $2n^2+2n+1$ distinct weights
$\mu+k\beta_1+\ell\beta_2$ with
$|k|+|\ell|\leq n$.
Therefore, by \eqref{eq-growth-linear},
$$
 \dim_\C U_{2n}m
 \geq(2n^2+2n+1)\dim_\C F_n
 \geq an(2n^2+2n+1).
$$

The above inequalities for  $\dim_\C U_{n}m$  and $\dim_\C U_{2n}m$ imply $\GK_U M=3$.
\end{proof}

\begin{proof}[Proof of Corollary~\ref{cor-GT-intersections}]
Let $\chi$ be the central character of $M$,
$\lambda\in\Supp M$, and
$A,B\in\{J_{12},J_{13},J_{23}\}$ with $A\ne B$.
By the graded presentation in Appendix~\ref{sec-algebra-check}
and Weyl-group symmetry, $R_{\lambda,\chi}$ is spanned by
the monomials $A^i[A,B]^\epsilon B^j$,
$i,j\geq0$, $\epsilon\in\{0,1\}$.
If $B$ acts locally finitely on $M_\lambda$, choose a nonzero
$B$-eigenvector $m\in M_\lambda$.
By Proposition~\ref{prop-reconstruction},
\[
M_\lambda=R_{\lambda,\chi}m
=\C[A]m+\C[A][A,B]m.
\]

For (i), choose $A$ and $B$ acting locally finitely on $M$.
Both summands in the above equality are finite dimensional
for every $\lambda\in\Supp M$. Thus all weight spaces of $M$
are finite dimensional, and hence each of the three algebras
$\Gamma_{ij}$ acts locally finitely on $M$.

For (ii), suppose that $r\geq3$ and $M$ is not residual.
Since $M$ is not $\Gamma_{12}$-Gelfand--Tsetlin,
we may take $A=J_{12}$ and choose $B\in\{J_{13},J_{23}\}$
such that $B$ acts locally finitely on $M$.
For $\lambda$ and $S$ as in Theorem~\ref{thm-uniformity},
the above equality shows that $M_\lambda$ is generated
by at most two elements over $\C[J_{12}]$.
Hence $r=\dim_k S^{-1}M_\lambda\leq2$, a contradiction.
\end{proof}

\appendix

\section*{Appendix}

\section{Racah relations for the Cartan centralizer}
\label{sec-algebra-check}

Fix $\lambda\in\h^*$ and a central character $\chi$, and put
$q=q_{\lambda,\chi}$. All identities in this section are in
$R_{\lambda,\chi}$. Set
$$
 K_0=[J_{12},J_{13}]
    =e_{31}e_{12}e_{23}-e_{32}e_{21}e_{13},
 \qquad a=c_2+\frac12\sum_{i=1}^3\lambda_i^2.
$$

Define
\begin{equation}\label{eq-corrected-b}
\begin{aligned}
 b_+&=(\lambda_1-\lambda_2)
 \left(\frac{(2+\lambda_3)c_2}{4}-\frac{c_3}{3}
              -\frac{\lambda_3(\lambda_3^2-4)}{8}\right),\\
 b_-&=(\lambda_1-\lambda_3)
 \left(\frac{(2+\lambda_2)c_2}{4}-\frac{c_3}{3}
              -\frac{\lambda_2(\lambda_2^2-4)}{8}\right)
\end{aligned}
\end{equation}
and
\begin{equation}\label{eq-omega}
 \omega=q\!\left(\frac12\right)q\!\left(-\frac32\right)
       -q\!\left(-\frac12\right)^2+2b_-+\frac{ab_+}{2}.
\end{equation}

With $\{X,Y\}=XY+YX$, the Racah relations in $R_{\lambda,\chi}$ are
\begin{equation}\label{eq-Racah1}
\begin{aligned}
 [J_{12},K_0]&=2J_{12}^2+2\{J_{12},J_{13}\}-aJ_{12}+b_+,\\
 [K_0,J_{13}]&=2J_{13}^2+2\{J_{12},J_{13}\}-aJ_{13}+b_-
\end{aligned}
\end{equation}
and
\begin{equation}\label{eq-Racah-scalar}
\begin{aligned}
 K_0^2={}&2\{J_{12}^2,J_{13}\}+2\{J_{12},J_{13}^2\}
       -4(J_{12}+J_{13})^2-a\{J_{12},J_{13}\}\\
       &+2(b_-+a)J_{12}+2(b_++a)J_{13}-\omega.
\end{aligned}
\end{equation}

To verify the identities in $U_0$, replace $\lambda_i,c_i$
by the central elements $d_i,C_i$ and reduce products to the
PBW basis corresponding to the ordered generators
$$
 e_{21},\ e_{31},\ e_{32},\ d_1-d_2,\ d_2-d_3,\
 e_{12},\ e_{13},\ e_{23}.
$$
The relations
$[e_{ij},e_{kl}]=\delta_{jk}e_{il}-\delta_{il}e_{kj}$
give equal coefficients on both sides of
\eqref{eq-Racah1} and \eqref{eq-Racah-scalar}.

We next show that \eqref{eq-Racah1}--\eqref{eq-Racah-scalar}, together
with $[J_{12},J_{13}]=K_0$, present $R_{\lambda,\chi}$.
Let $j_{12},j_{13},k_0$ be the principal symbols of
$J_{12},J_{13},K_0$. By Proposition~\ref{prop-pbw},
$$
 \gr R_{\lambda,\chi}\simeq
 \C[j_{12},j_{13},k_0]/
 \bigl(k_0^2-4j_{12}j_{13}(j_{12}+j_{13})\bigr),
$$
where $\deg j_{12}=\deg j_{13}=2$ and $\deg k_0=3$.
Indeed, $j_{12},j_{13}$ are the quadratic generators in
\eqref{eq-D4-graded}, and $k_0$ is twice its cubic generator.
In particular, $J_{12},J_{13},K_0$ generate $R_{\lambda,\chi}$.

Let $\mathscr R$ be the algebra defined by the stated Racah
relations, with filtered degrees $2,2,3$ on its three generators.
Their leading terms give a surjection from the displayed graded
hypersurface onto $\gr\mathscr R$.
The natural surjection $\mathscr R\to R_{\lambda,\chi}$ induces a
surjection $\gr\mathscr R\to\gr R_{\lambda,\chi}$.
The composite is an isomorphism by the preceding presentation of
$\gr R_{\lambda,\chi}$. Hence $\mathscr R\simeq R_{\lambda,\chi}$.

The formulas correspond to \cite[(80)--(83)]{CGPV}, with a correction
in the coefficients of \cite[(81b)]{CGPV}. Let $b_\pm'$ denote the
coefficients printed there, expressed in our coordinates. Then
$$
\begin{aligned}
 b_+-b_+'&=\frac{(\lambda_2-\lambda_3)(\lambda_1-\lambda_2)
                    (\lambda_3^2-4)}8,\\
 b_--b_-'&=-\frac{(\lambda_2-\lambda_3)(\lambda_1-\lambda_3)
                    (\lambda_2^2-4)}8.
\end{aligned}
$$

The value of the Racah central element in \cite[(83)]{CGPV}
agrees with $\omega$ in \eqref{eq-omega}.

\section{The quartic presentation}
\label{sec-quartic-check}

We verify the isomorphism in Proposition~\ref{prop-quartic}.
Using \eqref{eq-sum-J}, define in $R_{\lambda,\chi}$
$$
 u=J_{12}+\frac14,\qquad
 v=J_{12}+2J_{13}-\frac a2,\qquad
 w=K_0-\frac v2.
$$

Conversely,
$$
 J_{12}=u-\frac14,\qquad
 J_{13}=\frac12\left(v-u+\frac14+\frac a2\right),\qquad
 K_0=w+\frac v2.
$$

Write $p(t)=p_0(t^2)+tp_1(t^2)$ as in
Section~\ref{sec-main}. Substituting \eqref{eq-quartic} into the
definition of $p(t)$ gives the polynomial identities
\begin{align}
 \rho&=2q(-1/2)=b_+,\notag\\
 p_1\!\left(\frac14-t\right)
   &=-3t^2-2at-\frac{a^2}{4}+2b_--b_+,\notag\\
 p_0\!\left(\frac14-t\right)
   &=t^3-(4-a)t^2+
     \left(\frac{a^2}{4}-2b_--2a+b_+\right)t\notag\\
   &\quad-\omega+2b_-+\frac{ab_+}{2}
              -\frac12p_1\!\left(\frac14-t\right).
 \label{eq-p0p1-explicit}
\end{align}
Here $t$ is an indeterminate and
$\lambda_3=-\lambda_1-\lambda_2$.

The relations \eqref{eq-Racah1} and $[J_{12},J_{13}]=K_0$,
together with \eqref{eq-p0p1-explicit}, imply
$$
 [u,v]=2w+v,\qquad [u,w]=2vu+w+\rho,
 \qquad [v,w]=-v^2-p_1(u).
$$

Similarly, \eqref{eq-Racah-scalar} and the last identity in
\eqref{eq-p0p1-explicit} give
$w^2=v^2u+vw+\rho v+p_0(u)$.
Thus the assignments in \eqref{eq-D4-map} define a homomorphism
$D(q)\to R_{\lambda,\chi}$, which is surjective by the inverse
formulas above.

To prove injectivity, recall that the monomials
$v^iw^\epsilon u^j$, where $i,j\geq0$ and $\epsilon\in\{0,1\}$,
form a basis of $D(q)$ \cite[Proposition~2.5(i)]{Hartwig}.
By \eqref{eq-D4-graded}, the principal symbols of the
specified images of $u,v,w$ give
$$
 \gr R_{\lambda,\chi}\simeq
 \C[\bar u,\bar v,\bar w]/
 (\bar w^2-\bar u\bar v^2+\bar u^3).
$$

The images of these PBW monomials therefore have linearly
independent principal symbols. Hence $D(q)\to R_{\lambda,\chi}$
is an isomorphism, proving Proposition~\ref{prop-quartic}.

\section*{Index of notation}
\begin{description}[leftmargin=3.5cm,style=multiline,itemsep=2pt]
\item[$\g$, $\h$, $U$] $\mathfrak{sl}_3$, its diagonal Cartan
subalgebra, and $U(\g)$.
\item[$\varepsilon_i$, $Q$] The coordinate functionals on $\h$ and
the root lattice of $\g$.
\item[$M_\lambda$, $\Supp M$] The $\lambda$-weight space and the
weight support of a weight module $M$.
\item[$U_\beta$, $U_0$] The degree-$\beta$ component of the
$Q$-grading of $U$, and the centralizer of $\h$ in $U$.
\item[$E_{ij}$, $d_i$, $e_{ij}$] The elementary matrices and the
elements of $\g$ defined in Section~\ref{sec-main}.
\item[$C_2$, $C_3$] The generators of $Z(U)$ defined in
\eqref{eq-central-generators}.
\item[$J_{ij}$, $\Gamma_{ij}$] The root $\mathfrak{sl}_2$ Casimir
\eqref{eq-root-casimirs} and the corresponding Gelfand--Tsetlin subalgebra.
\item[$\cG_{ij}$] The set of isomorphism
classes of simple $\Gamma_{ij}$-Gelfand--Tsetlin modules.
\item[$\cG_{\rm rt}$] The set of isomorphism classes of simple weight
modules which are $\Gamma_{ij}$-Gelfand--Tsetlin for some $i<j$.
\item[$\bar\lambda$] The coset $\lambda+Q\in\h^*/Q$.
For each such coset, a representative $\lambda\in\bar\lambda$ is fixed
in Theorem~\ref{thm-classification}.
\item[$\lambda_i$, $c_2$, $c_3$] The scalars
$\lambda_i=\lambda(d_i)$ and $c_i=\chi(C_i)$ for a weight
$\lambda$ and a central character $\chi$.
\item[$R_{\lambda,\chi}$] The quotient of $U_0$ by the Cartan and
central-character relations at $(\lambda,\chi)$.
\item[$f_\chi$, $q_{\lambda,\chi}$] The central-character cubic
\eqref{eq-central-cubic} and the monic quartic \eqref{eq-quartic}.
\item[$\rho$, $p$, $p_0$, $p_1$] The scalar $\rho=2q(-1/2)$ and
the polynomials associated with a monic quartic $q$, with
$p(t)=p_0(t^2)+tp_1(t^2)$, as defined in Section~\ref{sec-main}.
\item[$D(q)$, $u$, $v$, $w$] Boddington's quantization of the type-$D_4$
Kleinian singularity and its generators, with defining relations
\eqref{eq-D-relations1}--\eqref{eq-D-relations2}.
\item[$K$, $k$] The fields $\C(x)$ and $\C(x^2)$, respectively.
\item[$\sigma$, $\iota$] The automorphisms of $K$ defined by
$\sigma(f(x))=f(x-1)$ and $\iota(f(x))=f(-x)$.
\item[$B$, $T$, $\sharp$] The skew Laurent polynomial algebra
$B=K[T,T^{-1};\sigma]$, its shift generator $T$, and the involution
$x^\sharp=-x$, $T^\sharp=T^{-1}$.
\item[$\cQ$] The fixed subalgebra $B^\sharp$, which is the
localization of $D(q)$ at $\C[u]\setminus\{0\}$.
\item[$\lbrack r,C\rbrack$] A class of matrices $C(x)\in\GL_r(K)$ satisfying
the reflection relation and irreducibility condition of
Section~\ref{sec-main}, modulo the  equivalence  relation
\eqref{eq-even-gauge}.
\item[$\cX$, $\cX_q$] The matrix classes $[r,C]$ and the
subset satisfying the two eigenvector tests \eqref{eq-rational-tests}.
\item[$\mathsf U$, $\mathsf V$, $\mathsf W$] The operators on $k^r$
corresponding to $u,v,w\in D(q)$, defined by
\eqref{eq-U-action}--\eqref{eq-V-action} and
$\mathsf W=\tfrac12([\mathsf U,\mathsf V]-\mathsf V)$.
\item[$N_C$] The simple $\cQ$-module on $k^r$ associated with
$[r,C]\in\cX$.
\item[$\mathscr B$, $\tau$] The skew group algebra
$B\rtimes\langle\tau\rangle$ and its order-two generator,
with $\tau b\tau=b^\sharp$.
\item[$\mathsf R$] The reflection operator
$\mathsf Rf(x)=f(-x)$ on $K^r$ in the matrix parametrization.
\item[$F(V)$, $\mathcal J(V)$] The induced module
$F(V)=U\otimes_{U_0}V$ and its maximal submodule with zero
$\lambda$-weight space, defined in Proposition~\ref{prop-reconstruction}.
\item[$L_{\lambda,\chi}(V)$] The unique simple quotient
$F(V)/\mathcal J(V)$ for a simple $R_{\lambda,\chi}$-module $V$.
\item[$S$] The set $\C[u]\setminus\{0\}$ in $D(q)$, identified
with $\C[J_{12}]\setminus\{0\}$ in $R_{\lambda,\chi}$.
\item[$\soc_R N$] The sum of all simple $R$-submodules of an
$R$-module $N$.
\item[$F(q)$, $s_0$, $s_1$] The principal flag
order of \cite{Hartwig}, which is Morita equivalent to $D(q)$, and the
elements of $\mathscr B$ used to define it in
Section~\ref{sec-finite-length}.
\item[$\theta_+$, $\theta_-$] The elements
$q(-x)T$ and $q(x)T^{-1}$ of $F(q)$.
\item[$\GK_U M$] Gelfand--Kirillov dimension of $M$.
\item[$K_0$, $a$, $b_\pm$, $\omega$] The commutator
$K_0=[J_{12},J_{13}]$ and the scalar coefficients in
Appendix~\ref{sec-algebra-check}.
\item[$\operatorname{ev}_\xi$] The evaluation functional
$f\mapsto f(\xi)$ on $\C[x^2]$ in Example~\ref{ex-GT-Hartwig}.
\end{description}

\subsection*{Disclosure of the use of AI and AI-assisted tools}

OpenAI's Astra 6 and Anthropic's Claude Opus 5.5 and Fable 5.2 were used to assist with manuscript drafting, language and structural
editing, and selected computations. In particular, Astra 6
was used in preparing the appendices and proposed
Remark~\ref{rmk-effective} on effectiveness.
The authors independently verified all mathematical
statements, proofs, calculations, references, and final
wording, and take full responsibility for the content
of the paper.

\medskip
\noindent\textsc{Dimitar Grantcharov}\\
Department of Mathematics, The University of Texas at Arlington,
Arlington, TX 76019, USA.\\
\textit{Email:} \href{mailto:grandim@uta.edu}{\texttt{grandim@uta.edu}}

\medskip
\noindent\textsc{Jonas T. Hartwig}\\
Department of Mathematics, Iowa State University,
Ames, IA 50011, USA.\\
\textit{Email:} \href{mailto:jth@iastate.edu}{\texttt{jth@iastate.edu}}

\medskip
\noindent\textsc{Khoa Nguyen}\\
Department of Mathematics and Statistics, Queen's University,
Kingston, Ontario, Canada.\\
\textit{Email:} \href{mailto:k.nguyen@queensu.ca}{\texttt{k.nguyen@queensu.ca}}

\end{document}